\documentclass[12pt,reqno]{amsart}
\usepackage{amsmath, amsthm, amssymb}
\usepackage[T1]{fontenc}
\usepackage[OT2, T1]{fontenc}
\usepackage[russian,english]{babel}
\usepackage{geometry}
\usepackage{cancel}
\usepackage{soul}
\usepackage{comment}
\usepackage{color}
\usepackage{amscd}
\usepackage{tabularx}
\usepackage{url}
\usepackage{eurosym}
\usepackage{braket}

\usepackage{amsrefs}
\usepackage{hyperref}
\usepackage{import}
\usepackage{example}
\usepackage{mathtools}
\mathtoolsset{showonlyrefs}
\usepackage{setspace}
\usepackage{verbatim}
\usepackage{mathrsfs}
\usepackage{dsfont}
\usepackage{amsbsy}
\usepackage{amstext}
\usepackage{amsthm}
\usepackage{amssymb}
\usepackage{xcolor}
\usepackage{cancel}
\usepackage{graphicx}
\usepackage[export]{adjustbox}
\usepackage{imakeidx}
\makeindex[columns=1, title=Index]

\usepackage{hyperref}
\hypersetup{colorlinks,linkcolor=red}
\usepackage{float}
\PassOptionsToPackage{normalem}{ulem}
\usepackage[toc,page]{appendix}
\usepackage{graphicx,tikz}
\usepackage{enumerate}

\usepackage[normalem]{ulem}

\usepackage{adjustbox,graphicx,subcaption}
\makeatletter
\usepackage{eurosym}
\usepackage{mathrsfs}
\usepackage{dsfont}
\usepackage{xcolor}
\usepackage{cancel}

\newtheorem{theorem}{Theorem}[section]
\newtheorem{lemma}[theorem]{Lemma}
\newtheorem{corollary}[theorem]{Corollary}

\newtheorem{proposition}[theorem]{Proposition}

 \newtheorem*{conj*}{Conjecture}

\theoremstyle{definition}

\theoremstyle{remark}
\newtheorem{remark}[theorem]{Remark}
\newtheorem*{fremarks*}{Further remarks}

\numberwithin{equation}{section}

\def \bbR {\mathbb R}

\def \bZ {\mathbb Z}

\def\bfa{{\mathbf a}}
\def\bfb{{\mathbf b}}
\def\bfc{{\mathbf c}}
 \def\bfe{{\mathbf e}}
\newcommand{\bde}{\tilde{\mathbf{e}}}
\def\bff{{\mathbf f}}
\def\bfg{{\mathbf g}}
\def\bfG{{\mathbf G}}
\def\bfh{{\mathbf h}}
\def\bdj{{\mathbf j}}
\def\bj{{\mathbf j}}
\def\bdJ{{\mathbf J}}

\def\bfp{{\mathbf p}}

\def\bfv{{\mathbf v}}
\def\bfw{{\mathbf w}}
\def\bfx{{\mathbf x}}
\def\bfy{{\mathbf y}}

\def\bfF{{\mathbf F}}

\def \sS {\mathscr S}

\def \rd {\mathrm d}

\newcommand{\fkN}{\mathfrak{N}}

\def \cC {\mathcal C}

\def \cE {\mathcal E}

\def \cI {\mathcal I}

\def \cL {\mathcal L}
\def \cM {\mathcal M}

\def \cS {\mathcal S}

\def \cW {\mathcal W}

\def \cZ {\mathcal Z}

\def \bzero {\mathbf 0}

\def \bgam {{\boldsymbol{\gam}}}
\def \bGam {{\boldsymbol{\Gamma}}}

\def \bxi {{\boldsymbol{\xi}}}

\def \bj {\boldsymbol{j}}

\def \cZR {\cZ_R}

\def \lesssim {\ll}
\def \gtrsim {\gg}

\def\C{{\mathbb C}}\def\N{{\mathbb N}}
\def\R{{\mathbb R}}
\def\Z{{\mathbb Z}}

\def \supp {{\mathrm{supp}}}

\def \ds1 {\mathds{1}}

\def\gam{{\gamma}} 

\def\Gam{{\Gamma}}

\def\eps{\varepsilon}
\def\implies{\Rightarrow}

\def\le{\leqslant} \def\ge{\geqslant}

\def\supp{\mathrm{supp }}

\def\izero{{[-1/2, 1/2]}}
\def\ione{{[-1, 1]}}
\def\itwo{{[-2, 2]}}
\def\ithree{{[-1.5, 1.5]}}
\def\gl{{(-10, 10)}}

\DeclareMathOperator{\dist}{dist}

\newcounter{@ToDo}
\newcommand{\todo@helper}[1]{({\color{blue}TODO~\arabic{@ToDo}: {#1\@addpunct{.}}})}
\newcommand{\todo}[1]{\stepcounter{@ToDo}\relax\ifmmode\text{\todo@helper{#1}}\else\todo@helper{#1}\fi}
\newcounter{@cdo}
\newcommand{\cdo@helper}[1]{({\color{red}CITE~\arabic{@cdo}: {#1\@addpunct{.}}})}
\newcommand{\cdo}[1]{\stepcounter{@cdo}\relax\ifmmode\text{\cdo@helper{#1}}\else\cdo@helper{#1}\fi}

\author[M. Chen, R. Srivastava, N. Technau]{Mingfeng Chen, Rajula Srivastava, Niclas Technau}

\address{Mingfeng Chen; Institut des Hautes \'Etudes Scientifiques, 
Universit\'e Paris-Saclay. 
Le Bois-Marie, 35 route de Chartres,  CS 40001,   91893 Bures-sur-Yvette, France
}

\email{chenmf@ihes.fr}

\address{Rajula Srivastava; 
Department of Mathematics, 
University of Wisconsin 480 Lincoln Drive, Madison, WI, 53706, USA}
\email{rsrivastava9@wisc.edu
}

\address{Niclas Technau; 
Department of Mathematics, 
University of Wisconsin 480 Lincoln Drive, Madison, WI, 53706, USA}
\email{technau@wisc.edu
}
\AtBeginDocument{\def\MR#1{}
}

\begin{document}

\title[On the Number of Integer Points near Curves]
{On the Number of Integer Points near Curves}
\date{\today}
\begin{abstract}
Let $q\geq 1$ be a large integer,
$\delta \in (0,1)$ be small, and let
$\mathcal{M}$ be a sufficiently smooth, nondegenerate curve in $\mathbb{R}^n$. In this paper, we establish upper bounds for the number of integer points $\mathbf{a}\in\mathbb{Z}^n$ within a distance of $\delta$ near a \emph{fixed} $q$-dilate of $\cM$. The result is sharp up to endpoints in dimensions $n\geq 6$ and improves the previous estimate of Hickman and the second author in dimensions $n\geq 4$. Our proof builds on the Fourier analytic approach of that work. The new ingredient is an estimate for rational points near a nested family of surfaces of intermediate dimensions, which replaces the volume-based counting estimates in the previous argument.

As a corollary, by summing over denominators $q\in [1, Q]$, we 
obtain a substantially simpler proof of 
sharp upper bounds for the number of rational points near curves in $\mathbb{R}^n$ for $n\geq 6$, recently obtained in \cite{gan2026sharp} using wave packet methods in dimensions $n\geq 4$. 
\end{abstract}

\maketitle

\section*{Role of AI}
While writing the paper \cite{chen2026sharp} for curves in $\mathbb{R}^3$ in Spring 2026, we were simultaneously developing the argument for counting rational points near nondegenerate curves in dimensions $n\geq 4$. 
We also had a heuristic argument for new lower bounds on $R(\delta, Q)$. 
In Fall 2026, we generalized the counter-example from our work \cite{chen2026sharp} to all dimensions in \cite{chen2026counterexamples} (with some assistance from ChatGPT 6 Astra). 

We then shared our unpublished argument with ChatGPT-6.1 Sol which was instrumental in simplifying our proof by providing two new ingredients. Firstly, it suggested the dual set-up of \S \ref{subsec setup} to reinterpret the counting problem near $X_d$ for $1\leq d\leq n-2$ as one near a nondegenerate curve in $\mathbb{R}^{d+1}$ but then freezing all coordinates except three. This reduces matters to a planar counting problem directly (instead of the more complicated induction argument using nondegenerate curves in all lower dimensions). Secondly, ChatGPT gave the idea of using the classical van der Corput exponential sums estimates to estimate lattice points in the case of small $v$ in the form of Proposition \ref{prop count v small}. This showed that it was possible to obtain an estimate of the form \eqref{eq interm counting} for $s<R^{-2/3}$ by using localization. 

While ChatGPT 6.1 Sol also suggested an approach for Proposition \ref{prop count v big} for large $s$, we chose to prove it in our own way by reformulating it in terms of a dual curve associated to the Frenet frame (as in \cite{hicksri25}) and using cancellation from oscillatory integrals via integration by parts (as in \cite{sst2023rational}). The proof implicitly relies on Legendre duality type arguments (previously developed in \cite{st2023, huangduke, sri24}). This manuscript is written and proofread after completion by us (the authors). The final draft was proofread another time using ChatGPT 6.2 Sol. Any gaps or inconsistencies still remaining are the authors' responsibility.

\section{Introduction}
Given a smooth function
$\bgam:\gl\rightarrow \R^n$, consider a curve 
\begin{equation}\label{def curve}
\cM=\bgam(\izero).
\end{equation}
The problem of counting integral points \textit{on} curves is classical and well studied:
dating back at least to work of Jarn\'ik \cite{jarnik1926gitterpunkte}
from 1926. From the sizable collection of classical and modern research
on the matter, we refer to \cite{swinnerton1974number, bombieripila, pila1991geometric, ellenberg2005uniform, heath2002density, walsh2015bounded} and the references therein. 

Let $\delta\in[0,1/2]$ and consider an integer $q\geq 1$.
This manuscript is concerned with estimating the number
of integer points $\mathbf{a}\in\mathbb{Z}^n$ such that the fraction $\mathbf{a}/q$ is within a distance of $\delta/q$ from $\cM$. More concretely, we are interested 
in determining the order of magnitude
of the counting function
    \begin{align}\label{def counting function}
        N_{\cM}(\delta, q):=
        \#  \{\bfa\in \Z^n: 
        \mathrm{dist}(\cM,\bfa/q)\leq \delta/q\}.
    \end{align}
We ask how small $\delta$ can be while the upper bound
$
N_{\mathcal M}(\delta,q)\lesssim \delta^{n-1}q
$
continues to hold uniformly in $q$.\footnote{Throughout the paper we use  the following notation: Given a list of objects/parameters $L$ and real numbers $A$, $B$, we write $A \lesssim_L B$ or $B \gtrsim_L A$ or $A = O_L(B)$ if $|A| \leq C_L |B|$ where $C_L > 0$ is a constant depending only on $L$ and underlying manifold $\cM$. We write $A\asymp_L B$ when both $|A| \lesssim_L |B|$ and $|B| \lesssim_L |A|$ hold.}

Let $\bff:U\to \mathbb{R}^M$ be a smooth function defined on an open set $U$. We say that $\bff$ is nondegenerate if the Wronskian of its derivative $W_{\bff'}(t):= (\bff^{(i)})_{1\leq i\leq M}$ satisfies
\begin{equation}
    \label{def nondeg}
    \det\, W_{\bff'}(t)\neq 0 \qquad \textrm{ for all } t\in U.
\end{equation}
Henceforth, we assume that $\bgam$ is nondegenerate on $\gl$ (and call $\cM$ a nondegenerate curve). This condition
ensures that $\cM$ cannot get stuck
in a fixed hyperplane and mimic lower-dimensional 
behavior. 
For $n\geq 2$, set
\begin{equation}\label{eq def alpha}
 \alpha(n):=\begin{cases}
    -\frac{4}{n^2+2n-3}, &\textrm{for odd } n,\\
    -\frac{4}{n^2+2n-4}, &\textrm{for even } n.
\end{cases}
\end{equation} 
Our main result establishes new upper bounds for $N_{\cM}(\delta, q)$ near nondegenerate curves in dimensions four and higher, which are sharp up to endpoints in dimensions greater than five. 

\begin{theorem}
\label{thm main}
Let $\cM$ be as in \eqref{def curve}. Let
$\bgam$ be nondegenerate.
If $\nu>0$ and $q\gtrsim_{\nu} 1$, then
\begin{equation}
\label{eq main est}
{N}_{\mathcal{M}}(\delta, q)\lesssim_{\cM,\nu} \delta^{n-1} q, \textrm{ whenever }
\begin{cases}
    q^{-\frac{1}{2n-1}+\nu}\leq \delta\leq 1/2, & \textrm{ for }4\leq n\leq 5,\\
    q^{\alpha(n)+\nu}\leq \delta\leq 1/2, & \textrm{ for }n\geq 6\,.
\end{cases}
\end{equation}
Here the implicit constant depends only on $\cM$ and $\nu$.
\end{theorem}
For a nondegenerate curve $\cM$ in $\bbR^3$, of which the moment curve
$(t,t^2,t^3)$ 
is a prototypical example, it was shown in \cite{huang19} that
the heuristic upper bound $N_{\cM}(\delta, q)\lesssim \delta^2q$  is true when $\delta \gtrsim q^{-\frac15}(\log q)^{\frac25}$ and $q\gtrsim 1$.
In \cite{hicksri25}, J. Hickman and the second author generalized this result to higher dimensions. More specifically, \cite{hicksri25} established that if $\nu>0$ then
\begin{equation}\label{eq hs ub}
    N_{\cM}(\delta,q)\lesssim_{\nu} \,\delta^{n-1} q \textrm{ for } q\gtrsim_{\nu} 1 \textrm{ and } \delta \geq q^{\beta_{\textrm{HS}}(n)+\nu},
\end{equation}
where
\begin{equation}\label{eq delta range}
    \beta_{\textrm{HS}}(n):=\alpha(n+1)=\begin{cases}
    -\frac{4}{n(n+4)}, & \textrm{ for even } n,\\
    -\frac{4}{n(n+4)-1}, & \textrm{ for odd } n.    
    \end{cases}
\end{equation}
Theorem \ref{thm main} thus upgrades the range of $\delta$ for which \eqref{eq hs ub} is true  from $\delta \geq q^{\beta_{\textrm{HS}}(n)+\nu}$ to $\delta\geq q^{-\frac{1}{2n-1}+\nu}$ for $n=4,5$ and $\delta \geq q^{\alpha(n)+\nu}$ for $n\geq 6$. If $n\geq 6$, this turns out to be sharp.

\subsection*{Sharpness of Theorem \ref{thm main}}
The present paper subsumes our recent note \cite{chen2026counterexamples} which
showed that there are more rational
points near the moment curve 
$$
\Gam_n=\{(t,t^2,\ldots,t^n): t\in [-1, 1] \}
$$
than previously expected. 
In Section \ref{subsec lower bound proof}, we use a new argument to show
that the result from \cite{chen2026counterexamples}
can be sharpened to lattice points with a fixed denominator.
\begin{proposition}\label{prop lower bound}
Suppose $n\geq 3$.
Then, for any large enough $q\geq 1$, the upper bound $ N_{\Gamma_n}(\delta, q)\leq \delta^{n-1}q$
implies $\delta \gtrsim q^{\alpha(n)}$.

\end{proposition}

\subsection*{Application to Counting Rational Points near Curves}
The problem of counting rational points near manifolds has seen rapid development recently. It is also closely related to questions in Diophantine approximation and the dimension growth problem for submanifolds of $\mathbb{R}^n$ (see Section 1.2 and Conjecture 1.7 in \cite{sri24}). For results on rational point counting near planar curves, hypersurfaces and general smooth manifolds, see \cite{Bers12, sst2023rational, huangduke, st2023, chen2025rational, by23, sri24, vaughan2006diophantine, berdat2025rational, berdat2026close, smith2025lattice, huang2018plancurves, huang2015rational, lettington1, lettington2, hsw25, stk26} and also Huxley's book \cite{huxley1996area}. For $\delta\in[0,1/2]$ and integer $Q\geq 1$, the function 
\begin{equation}
    \label{eq def rational pt}
    R_{\cM}(\delta, Q):=\sum_{q=1}^Q N_{\cM}(\delta, q)
\end{equation}
counts the number of rational points with denominator $q$ varying over the interval $[1, Q]$ at a distance $\delta/q$ from $\cM$. As a corollary of Theorem \ref{thm main}, by summing over denominators $q\in [1, Q]$, we 
obtain a substantially simpler proof of 
sharp upper bounds for the number of rational points near curves in $\mathbb{R}^n$ for $n\geq 6$, recently obtained in \cite{gan2026sharp} using wave packet methods when $n\geq 4$. 
\begin{corollary}\label{cor rational point app}
Let $n\geq 6$, and $\nu>0$.
Recall $\alpha$ from \eqref{eq def alpha}. Then,
$$ 
R_{\cM}(\delta, Q)\lesssim_{\cM,\nu} \delta^{n-1}Q^2\,\,
\mathrm{whenever}\,\, Q^{\alpha(n)+\nu}\leq \delta \leq 1/2.
$$
\end{corollary}

Until very recently, it was widely believed that the upper bound for $R_{\cM}(\delta, Q)$ above should be true for $\delta>Q^{-\frac{1}{n-1}}$. However, in the summer of 2026, the authors and A. Seeger showed in \cite{chen2026sharp} that the conjectured upper bound  ${R}_{\cM}(\delta,Q)\lesssim_{\eps} \delta^{n-1} Q^{2}$  fails  if $\delta<Q^{\alpha(3)}$, at least when $\cM$ is the moment curve $\{(t, t^2, t^3): t\in \izero\}$.
Further, for $n=3$, this paper established the expected upper bound in the range $\delta > Q^{\nu-\frac{1}{3}}$, for $\nu>0$ for all nondegenerate smooth curves, which is optimal up to endpoints. See also \cite{stk26} for an alternative geometric approach.

In a follow-up note \cite{chen2026counterexamples}, the authors of the current manuscript built on the example introduced in \cite{chen2026sharp} (with some A.I. assistance) to show that the condition $\delta\gtrsim Q^{\alpha(n)}$ was necessary for this upper bound to hold in dimensions $n\geq 4$. A similar family of counterexamples appeared simultaneously in \cite{gan2026sharp}, in which the authors established the expected upper bound on $R_{\cM}(\delta, Q)$ in sharp range of $\delta>Q^{\alpha(n)}$, thereby extending the result from \cite{chen2026sharp} for space curves in $\mathbb{R}^3$ to nondegenerate curves in dimensions $n\geq 4$, again using some A.I. assistance.

\subsection*{Structure of the Paper}
Section \ref{sec picking up} recalls relevant results 
and notation from \cite{hicksri25}. Fix $q$. We smooth $N(\delta, q)$ and use Poisson summation to bound it by a sum of oscillatory integrals.
We then reduce matters to counting the number $\#S^{q,R}(\lambda)$ of integer frequencies, of size $R$, for which the corresponding oscillatory integral has decay rate about $\lambda^{-1}$. This leads to a system of dual counting problems involving submanifolds $X_2\subseteq
X_3 \subseteq \ldots \subseteq 
X_{n-2}\subseteq \mathbb{R}^n$. These will be defined in terms of the $(n-1)$ normal cone arising from the Frenet frame associated to $\cM$.

Section \ref{sec finer counting} introduces the main new ingredient, Theorem \ref{thm main counting est}, which establishes new upper bounds for integer points contained in $O(R^{-1})$ sized neighborhoods of $X_d$. It also explains how Theorem \ref{thm main} follows from this result.
Section \ref{sec deduction} 
divides the proof of Theorem \ref{thm main counting est} into two key propositions, which estimate rational points associated to certain planar curves whose curvature can degenerate. Using a duality argument in \S\ref{subsec setup}, we reinterpret the integer points near $X_d(s)$ as rational points near a non-degenerate curve in $\mathbb{R}^{d+1}$ of the shape $(1, t, \phi, f_3, \ldots, f_{d+1})$ with $\phi''\asymp 1$. We then freeze the coefficients of $f_3, \ldots, f_{d+1}$ to write $F_{\bfp}(t):=a+bt+c\phi(t)+H(t)$ for $\bfp=(a, b, c)\in\mathbb{Z}^3$. This reduces the problem to a planar one counting points $\bfp$ for which $F_{\bfp}(t)$ and $F_{\bfp}'(t)$ are small at some point $t$ but $|F_{\bfp}''(t)|\asymp v\in [R^{-1}, R]$.

Section \ref{sec big v} establishes Proposition \ref{prop count v big} in the ``large curvature case'' when $v\in [R^{1/3}, R]$ , by counting tuples $(a, b, c)$ as rational points near the planar curve $(t, \phi(t))$. It forms the heart of the proof of Theorem \ref{thm main counting est} and contains the main Fourier analytic arguments.
Section \ref{sec small v} establishes Proposition \ref{prop count v small} in the ``small curvature case'' for $v\in [R^{-1}, R^{1/3}]$ using
(classical) exponential sum techniques of van der Corput. In particular, it is shown that for small $v$, the coefficients $(b, c)$ are localized near a planar curve essentially parametrized by $(H''(t), H'(t))$.
In Section \ref{subsec lower bound proof}, prove the sharpness of Theorem \ref{thm main} via Proposition
\ref{prop lower bound}. This was previously established in \cite{chen2026counterexamples} for rational points near curves and we present a new argument generalizing this to integer points.

Appendix \ref{app sec frenet frame} 
contains auxiliary statements about the Frenet frame associated to a non-degenerate curve in $\mathbb{R}^m$ and other straighforward consequences of nondegeneracy, while Appendix \ref{sec app ibp} states a useful formulation of repeated integration by parts.

\subsection*{Notation} All vectors shall be denoted by boldface letters, e.g., $\bfx $. We shall use $|\cdot|$ to denote the $\ell^\infty$ norm of the vector under consideration. For $t\in \mathbb{R}$, we define
$e(t):=e^{2\pi i t}.$

\subsection*{Acknowledgment}
This research is supported in part by a National Research Agency (ANR) grant number ANR-25-CFFS-0012 under the France 2030 program (M.C.), a U.S. NSF grant 2554830 (R.S.), a Simons Foundation Grant SFI-MPS-TSM-00025353 (N.T.), and the University of Wisconsin–Madison, Office of the Vice Chancellor for Research with funding from the Wisconsin Alumni Research Foundation (R.S. and N.T.). Further, this material is based upon work supported by the Swedish Research Council under grant no. 2021-06594 while R.S. was in residence at Institut Mittag-Leffler in Djursholm,
Sweden during Fall 2026. She thanks the organizers, administrative staff and fellow participants for a productive stay.

\section{Picking up the thread from  \cite{hicksri25}}\label{sec picking up}
\subsection{Standard Reductions}
Our curve $\cM$ can be locally parametrised as the graph of a $C^{\infty}$ function of a single variable. Using compactness to cover $\cM$ by a finite number of local charts arising from such a parametrisation, and then by scaling, translation and a relabelling of the coordinates, we may assume without loss of generality that $\cM$ has the representation
\begin{equation}
    \label{eq curve}
    \cM := \big\{\bgam(t)=(t, \tilde{\bgam}(t)) : t \in \izero \big\}
\end{equation}
where $\tilde{\bgam}:=(\gamma_2, \ldots, \gamma_n) \colon \izero \to \R^{n-1}$ is a restriction of a smooth function defined on $\gl$.
As is standard in literature (see \cite{huangduke, sst2023rational, st2023, sri24, hicksri25}), we shall work with a smooth version of the counting function $N_{\cM}(\delta, q)$. We bound
\begin{equation}
    \label{def main cfunc}
    N_{\cM}(\delta, q)\leq \fkN_{\cM}(\delta, q) 
    = \fkN_{w, \eta, \cM}(\delta, q)
    :=\sum_{{a\in \mathbb{Z}}}
    \sum_{\bfb\in \mathbb{Z}^{n-1}}w(a/q)\, 
    \eta\left(\delta^{-1}(q\widetilde{\bgam}(a/q)-\bfb)\right).
\end{equation}
Here, $w:\mathbb{R}\to [0, 1]$ and $\eta:\mathbb{R}^{n-1}\to \R$ are smooth functions such that $\supp\, w \subseteq \ione$ with $w(t) = 1$ for all $t \in \izero$ and $\supp\, \eta \subseteq [-2, 2]^{n-1}$ with $\eta(\bfy) = 1$ for all $\bfy \in [-1,1]^{n-1}$.
Using the Poisson summation formula for $\eta$, we get
\begin{equation}
\label{eq red 1}
\fkN_{\cM}(\delta, q)= \delta^{n-1}\sum_{0 \leq| \tilde{\bdj} |
\lesssim q^{\varepsilon}/\delta} \widehat{\eta}(\delta \tilde{\bdj})  \sum_{a \in \Z}  e(q\tilde{\bdj}\cdot\tilde{\bgam}(a/q)) w(a/q) + O_{\varepsilon}(1).
\end{equation}
Another Poisson summation and a change of variables yield 
\begin{equation}
\label{eq pois 2}
  \sum_{a \in \Z} e(q\tilde{\bdj}\cdot\tilde{\bgam}(a/q)) 
  w(a/q) = q \sum_{k \in \Z} 
  \int_{\R} e(q\tilde{\bdj}\cdot\tilde{\bgam}(t)-tk) w(t)\, dt.
\end{equation}
Non-stationary phase shows that the terms corresponding to 
$|k|\gtrsim q^{\varepsilon}\delta^{-1}$ contribute only a negligible error (see \cite[Lemma 2.1]{hicksri25}). We write
from now 
$\bdj = (-k, \tilde{\bdj})\in \mathbb{Z}\times\mathbb{Z}^{n-1}$. 
We let
\begin{equation*}
    \bdJ=\bdJ(q, \delta):=\{\bdj\in \mathbb{Z}^{n}: 0<|\bdj|\lesssim q^{\varepsilon}\delta^{-1}\}
    \,\, \mathrm{and} \,\,
    \cI_{\cM}(q; \bj) := \int_{\R} e\left(q\bdj\cdot\bgam(t)\right) w(t)\, dt.
\end{equation*}
Put $k_0:=\widehat{\eta}(\bzero)\widehat{w}(0)$.
Combining these steps and isolating 
the contribution of $\bdj=\bzero$, we get
\begin{equation}
    \label{eq def sigma}
    \fkN_{\cM}(\delta, q) = k_0\delta^{n-1}q + 
    \Sigma_{\cM}(q, \delta)+O_{\eps}(1),\, \textrm{ with } 
    \Sigma_{\cM}(q, \delta) := \delta^{n-1} q  \,\sum_{\bdj\in \bdJ} \widehat{\eta}(\delta \bdj)\, \cI_{\cM}(q; \bdj)\,.
\end{equation}
\subsection{Estimating Oscillatory Integrals via the H-Functional}
Define the \textit{$H$-functional} associated to $\bgam$ to be
\begin{equation}
    \label{eq def h func}
    H_{\bgam}(\bxi) 
    := \inf_{t \in \ione} \max_{1 \leq r \leq n} \big|\bgam^{(r)}(t) 
    \cdot \bxi \big|^{1/r} \qquad \textrm{for all $\bxi \in {\R}^n$.}
\end{equation}
From \cite[Corollary 3.2]{hicksri25}, for $\bxi \in {\R}^n\setminus\{0\}$, we have 
\begin{equation*}
    \label{eq ndg ACK}
    \Big|\int_{\R} e\left(\bgam(t) \cdot \bxi\right) w(t)\, dt\Big| \lesssim (1 + H_{\bgam}(\bxi))^{-1}.
\end{equation*}
\noindent We estimate the right-hand side of \eqref{eq def sigma} using the above to obtain
\begin{equation*}
    \Sigma_{\cM}(q, \delta) \lesssim \delta^{n-1} q  \,\sum_{\bdj\in \bdJ} \widehat{\eta}(\delta j)\, H(q; \bdj)^{-1}, 
    \textrm{ where } H(q;\bdj):=H_{\bgam}(q\bdj).
\end{equation*}
Decomposing the sum on the right of \eqref{eq def sigma} 
in $\bdj$ dyadically yields
\begin{equation*}
  \Sigma_{\cM}(q, \delta) \lesssim \delta^{n-1}  q \sum_{\substack{
  R \lesssim  q^{\varepsilon}\delta^{-1} \\ \mathrm{dyadic}}}\sum_{\substack{\bdj \in \Z^n \\ R/2 \leq |\,\bdj\,| < R}}    H(q; \bdj)^{-1},
\end{equation*}
where the sum in $R$ is over all integers $R = 2^k$ 
with $k \in \N_0$ and $0 \leq k \leq 
\frac{\log (q^{\varepsilon}\delta^{-1})}{\log 2}+O(1)$.

Given $R, \lambda > 0$ and $q\in \mathbb{Z}$ with $q\geq 1$, define the level sets
\begin{equation}\label{eq: sublevel}
    S^{q,R}( \lambda) := \big\{\bdj \in \Z^n  : R/2 \leq |\,\bdj\,| < R \textrm{ and } \lambda/2 \leq H(q; \bdj) < \lambda\big\}.
\end{equation}
Due to the nondegeneracy of $\bgam$, we have $(1 + |\bxi|)^{1/n} \lesssim 1 + H_{\gamma}(\bxi)$ for all $\bxi\in\mathbb{R}^n$. 
Thus,
\begin{equation*}
    \sum_{\substack{R \lesssim  q^{\varepsilon}\delta^{-1} \\ \mathrm{dyadic}}}\sum_{\substack{\bdj \in \Z^n: \\ R/2 \leq |\,\bdj\,| < R}}    H(q; \bdj)^{-1}\lesssim 
    \sum_{\substack{R\lesssim  
    q^{\varepsilon}\delta^{-1} \\ \mathrm{dyadic}}}  \sum_{\substack{(qR)^{1/n} \lesssim \lambda  \\ \lambda\, \mathrm{dyadic}}} \#S^{q,R}( \lambda)\cdot \lambda^{-1}.
\end{equation*}
As in \cite[Sect. 3.2]{hicksri25},
we divide $\lambda$ dyadically in
$(qR)^{1/n} \lesssim \lambda\leq (qR)^{1/2}$, and
$\lambda\geq (qR)^{1/2}$. So,
\begin{equation}
    \label{eq red 4}
    \Sigma_{\cM}(q, \delta) \lesssim \Sigma_{\cM}^{\mathrm{near}}(q, \delta) + \delta^{n-1}  q \sum_{\substack{R\lesssim  q^{\varepsilon}\delta^{-1} \\ \mathrm{dyadic}}}  
    \frac{R^n}{(qR)^{1/2}}\lesssim  \Sigma_{\cM}^{\mathrm{near}}(q, \delta) + q^{n\varepsilon}\delta^{n-1}q\, (q^{-\frac{1}{2n-1}} \delta^{-1} )^{\frac{2n-1}{2}}
\end{equation}
where
\begin{equation}
\Sigma_{\cM}^{\mathrm{near}}(q, \delta) := \delta^{n-1} q \sum_{\substack{R\lesssim  
q^{\varepsilon}\delta^{-1} \\ \mathrm{dyadic}}}  \sum_{\substack{(qR)^{1/n} \lesssim \lambda \leq (qR)^{1/2} \\\lambda\,  \mathrm{dyadic}}} \#S^{q,R}( \lambda)\cdot  \lambda^{-1}\,.   
\end{equation}

\subsection{Passing to the dual $(n-1)$ normal cone}
Let $\bde_1, \dots, \bde_n$ denote the Frenet frame associated to the curve $\cM$; i.e.
the orthonormal system obtained from applying the Gram--Schmidt 
process to $\bgam^{(1)}(t), \dots, \bgam^{(n)}(t)$. Following \cite[Section 4.2]{hicksri25}, we can write
$$S^{q,R}( \lambda) \subseteq \left\{ \bdj\in\mathbb{Z}^n : R/2\leq |\bdj|<R,  \exists t\in \ione \textrm{ with } |\bdj\cdot\bde_r(t)| \lesssim \frac{\lambda^r}{q},\, 1 \leq r \leq n \right\}.$$

By passing to a local portion of the curve, scaling, translating and relabelling the coordinates, we may assume without loss of generality that $\bde_{n,n}(t) \neq 0$ for all $t \in \gl$.
We define functions $\bfG \colon \gl \to \mathbb{R}^n$ and $\bfg \colon \gl \to \mathbb{R}^{n-1}$ by
\begin{equation}
    \label{eq G def}
    \bfG(t) :=
    \frac{1}{\bde_{n,n}(t)} \bde_n(t), \qquad \bfG(t)=
     \begin{bmatrix} 
     \bfg(t) \\ 1 
     \end{bmatrix}.
\end{equation}

Using the Frenet-Serret equations, one can show that $\bfg$ is a nondegenerate function in $\mathbb{R}^{n-1}$ (see \S\ref{app sec frenet frame} for a proof).
For any $\bxi = (\xi_1, \dots, \xi_n) \in {\R}^n$ and $t\in \itwo$, we know that $\bxi - \xi_n \bfG(t) \in {\R}^{n-1} \times \{0\}$. Using the nondegeneracy of $\bfg$, and a bit of linear algebra as in \cite[Section 4.2]{hicksri25}, we conclude that there exist coefficients $u_1, \dots, u_{n-1} \in \R$ such that
\begin{equation*}
    \bxi - \xi_n \bfG(t) = \sum_{r = 1}^{n-1} u_r \bfG^{(r)}(t),\,  \textrm{ with } |u_r| \lesssim \sum_{s=1}^{n-r}|\bdj\cdot\bde_s(t)| \lesssim q^{-1}\lambda^{n-r}\,.
\end{equation*}
It thus follows that 
\begin{equation}
\label{eq subelevel contain}
    S^{q,R}( \lambda) \subseteq \mathbb{Z}^n\cap\left\{\sum_{r=0}^{n-1}u_r\bfG^{(r)}(t): 
    \begin{array}{l}
         t\in \ione,\, |u_0|\lesssim R,\\
           |u_r| \lesssim 
    \min\big(R,\frac{\lambda^{n-r}}{q}\big) 
    \textrm{ for } 1 \leq r < n
    \end{array}
    \right\}.
\end{equation}

\section{A finer counting estimate}\label{sec finer counting}
Let $\bfg$ and $\bfG$ be as defined in \eqref{eq G def}. For $2\leq d\leq n-2$, let
\begin{equation}
\label{eq def Xd}
 X_{d}(R,s)=\left\{\sum_{r=0}^{d-1}u_r\bfG^{(r)}(t):
 t\in \ione,\, |u_r|\lesssim R
 \textrm{ for } 0\leq r\leq d-2,\, |u_{d-1}|\lesssim Rs
 \right\}.
\end{equation} For $d=1$ we drop $s$ and simply define
\begin{equation}
\label{eq def X1}
X_1(R)=\{u_0\bfG(t):t\in \ione, \vert u_0 \vert \lesssim R\}.
\end{equation}
In this paper, we establish a new estimate for integer points in an $O(R^{-1})$ neighborhood of $X_d(s)$ for $2\leq d\leq n-2$. 
Let $C_d(R, s)$ denote the number of integer vectors $\bfp\in \mathbb{Z}^{n}$, with
$|\bfp|\asymp R$, which are within $O(R^{-1})$ of
$X_d(s)$:
i.e. 
\begin{equation}
C_d(R, s):= \# \{\bfp\in \mathbb{Z}^{n}: |\bfp|\asymp R,\, 
\dist(\bfp,  X_{d}(R,s))\lesssim R^{-1}\},
\end{equation}
and $C_1(R):=\# \{\bfp\in \mathbb{Z}^{n}: |\bfp|\asymp R,\,
\dist(\bfp, X_1)\lesssim R^{-1}\}$.
 The following theorem is our main new ingredient.
\begin{theorem}
\label{thm main counting est}
For every $\nu>0$ and $2\leq d\leq n-2$, 
\begin{equation}
    \label{eq interm counting}
    C_d(R, s)\lesssim_{\nu} \begin{cases}
    R^{d+\nu}s^{1/3}, & \mathrm{if}\, R^{-2}\leq s\leq 1,\\
    R^{d-1+\nu}, &  \mathrm{if}\, 0<s\leq R^{-2}.
    \end{cases}
\end{equation}
For every $\nu>0$, we also have $C_1(R)\lesssim_\nu R^{1+\nu}$.
\end{theorem}

\begin{remark}
    The work \cite{hicksri25} uses a simple volume-based estimate to count integer frequencies in $O(1)$ neighborhoods of $C_d(R, s)$ for $1\leq d\leq n-1$. More specifically, Lemma 4.2 and Corollary 4.3 from \cite{hicksri25}, yield an upper bound for the number of integer points in an $O(1)$ neighborhood of $X_d(R, s)$ of the form
    $
        R^{d+1} \min \{ 1, s \}
    $
    for $s\geq R^{-1}$,
    In contrast, Theorem \ref{thm main counting est} counts integer points in an $O(R^{-1})$ neighborhood of $X_d(R,s)$ and yields a better counting estimate for both $s=1$ and $s=R^{-2}$ by saving one power of $R$. The estimate for $s\in (0, R^{-2}]$ is a consequence of using the counting estimates of Huxley and Vaughan--Velani (see \cite{huxley1994rational, vaughan2006diophantine}) for planar curves after projection. 
\end{remark}

\subsection{Proof of Theorem \ref{thm main}, given Theorem \ref{thm main counting est}} 
\label{subsec proof thm main}

Our starting point is \eqref{eq red 4}. Set $$\Lambda=\Lambda_n^{q, R}:=
\{\lambda \textrm{ dyadic }:(qR)^{1/n} \lesssim \lambda \leq (qR)^{1/2} \}.$$
For each $\lambda\in \Lambda$ with $\lambda\leq (q/R)^{1/2}$, 
let $1 \leq D(\lambda) \leq n-2$ be the minimal value of  $d\in \{1, \ldots, n-2\}$ such that 
$\frac{\lambda^{n-d}}{q}\leq R^{-1}\,.$
Further, for $1\leq d\leq n-2$, let
$
   \Lambda(d) := \{ \lambda \in \Lambda : D(\lambda) = d \}.  
$
For $\lambda\in \Lambda(d)$, it is clear that the cardinality of the set on the right in \eqref{eq subelevel contain} is bounded from above by $C_d(R, s)$ or $C_1(R)$, with $s=\frac{\lambda^{n-d+1}}{qR}\geq R^{-2}$ and $u_0=j_n$. We apply Theorem \ref{thm main counting est} to conclude for $\lambda\in \Lambda(d)$ that
\begin{equation*}
    \#S^{q, R}(\lambda) 
    \lesssim_{\eps} 
    \begin{cases}
     R^{d+\eps}\min\left\{1, \frac{\lambda^{n-d+1}}{qR}\right\}^{1/3}, & \textrm{ for } 2\leq d\leq n-2,\\
     R^{1+\eps}, & \textrm{ for } d=1\,.
    \end{cases}
\end{equation*}
Splitting the sum in $\lambda \in \Lambda(d)$, we have
\begin{equation*}
\sum_{\substack{\lambda \in \Lambda(d): \\ \lambda \geq (qR)^{\frac{1}{n-d+1}}}} \lambda^{-1}  + \sum_{\substack{\lambda \in \Lambda (d): \\ \lambda \leq (qR)^{\frac{1}{n-d+1}}}} \Big(\frac{\lambda^{n-d+1}}{q R}\Big)^{1/3} \lambda^{-1} \lesssim (1+\log R) (qR)^{-\frac{1}{n-d+1}}
\end{equation*}
where the logarithm stems from the special case $d=n-2$.
For $2\leq d\leq n-2$, using the above, we can estimate, 
\begin{equation}
\label{eq d 2 n-2}
 \delta^{n-1} q  \sum_{\substack{1\leq R\lesssim 
 q^{\varepsilon}\delta^{-1} \\ \mathrm{dyadic}}}  \sum_{\lambda \in \Lambda(d)} \# S^{q, R}(\lambda)\cdot\lambda^{-1} \lesssim \delta^{n-1-\eps}q^{1+n\varepsilon} \cdot\big( q^{-\frac{1}{n-d+1}} \delta^{-(d - \frac{1}{n-d+1})}\Big).
\end{equation}
When $d=1$, we have the simpler estimate
\begin{equation}
\label{eq d 1}
 \delta^{n-1} q  \sum_{\substack{1\leq R \lesssim 
 q^{\varepsilon}\delta^{-1} \\ \mathrm{dyadic}}}  \sum_{\lambda \in \Lambda(1)} \# S^{q, R}(\lambda)\cdot\lambda^{-1} \lesssim \delta^{n-1-\eps}q^{1+n\varepsilon} \cdot\big( q^{-\frac{1}{n}} \delta^{-(1 - \frac{1}{n})}\big).
\end{equation}
Further, for 
$(q/R)^{\frac{1}{2}}\leq\lambda\leq (qR)^{1/2}$, 
we can use the volume based estimate \cite[Corollary 4.3]{hicksri25},
with $\max\{T_0, \ldots, T_{n-3}\}\lesssim R$ and $T_{n-2}=\max\left\{1, \min\left\{R, \frac{\lambda^2}{q}\right\}\right\}=\max\left\{1, \frac{\lambda^2}{q}\right\}$ to get
\begin{align}
    &\delta^{n-1} q\sum_{\substack{1\leq R \lesssim 
    q^{\varepsilon}\delta^{-1} \\ \mathrm{dyadic}}}\sum_{(q/R)^{\frac{1}{2}}\leq\lambda\leq (qR)^{1/2}} \# S^{q, R}(\lambda)\cdot\lambda^{-1}\\
    &\lesssim_{\eps}   \delta^{n-1} q
    \sum_{\substack{1\leq R\lesssim 
    q^{\varepsilon}\delta^{-1} \\ \mathrm{dyadic}}}\sum_{(q/R)^{\frac{1}{2}}\leq\lambda\leq (qR)^{1/2}}R^{n-1}\max\left\{1, \frac{\lambda^2}{q}\right\} \lambda^{-1}
    \lesssim \delta^{n-1-\eps}q^{1+n\varepsilon}\left(q^{-\frac{1}{2}}\delta^{-n+\frac{1}{2}}\right).
\end{align}
Summing over $1\leq d\leq n-1$, and using \eqref{eq d 2 n-2}, \eqref{eq d 1} and the above estimate, we get
\begin{align}
    &\Sigma_{\cM}^{\mathrm{near}}(q, \delta) 
    \lesssim 
    \delta^{n-1-\eps}q^{1+n\varepsilon} \bigg((q^{-\frac{1}{2n-1}} \delta^{-1} )^{\frac{2n - 1}{2}}+\sum_{1\leq d\leq n-2} q^{-\frac{1}{n-d+1}} \delta^{-(d - \frac{1}{n-d+1})}\bigg).
    \label{eq near est}
\end{align}
From \eqref{def main cfunc}, \eqref{eq def sigma}, \eqref{eq red 4} and the above inequality, we deduce 
$N_{\cM}(\delta, q) 
\lesssim_{\varepsilon} \delta^{n-1-\eps} q^{1+n\varepsilon}$
if
\begin{equation}
    \label{eq opt eq}
    \delta>q^{-\frac{1}{2n-1}}\qquad \textrm{ and } \qquad \max_{1\leq d\leq n-2} \delta^{-d+\frac{1}{n-d+1}}q^{-\frac{1}{n-d+1}}\leq 1.
\end{equation}
With $P(X):=X(n-X+1)-1$ and $\kappa(d):=1/P(d)$, the second condition can be expressed as
$\delta\geq \max_{1\leq d\leq n-2}q^{-\kappa(d)}$. Since $P(X)$ attains its maximum at $X=\frac{n+1}{2}$, we conclude that
\begin{equation}\label{eq optimization}
\max_{1\leq d\leq n-2} -\frac{1}{P(d)}=\begin{cases}
    -\kappa\left(\frac{n+1}{2}\right)=-\frac{4}{n^2+2n-3}, 
    &\textrm{ for odd } n,\,\\
    -\kappa\left(\frac{n}{2}\right)=-\kappa\left(\frac{n+2}{2}\right)=-\frac{4}{n^2+2n-4}, &\textrm{ for even } n.
\end{cases}
\end{equation}
The above is at least $-1/(2n-1)$ whenever $n\geq 6$. For $n=4$ and $n=5$, the decisive condition is $\delta>q^{-1/(2n-1)}$ instead, which leads to the smaller range of $\delta$.
By choosing $\eps>0$ small enough in terms of $\nu$, we obtain Theorem \ref{thm main} for $n\geq 4$.
\begin{remark}
    We point out that in \cite{hicksri25}, the parameter $D(\lambda)$ was defined with the cut-off on the right being $1$ instead of $R^{-1}$, due to the fact that the neighborhood being considered there was of radius $O(1)$ instead of $O(R^{-1})$. The proof also shows that to obtain the conjectured exponent $\alpha(n)$, we needed to ``only'' needed save a single power of $\delta^{-1}$ in the estimation of error terms from \cite{hicksri25}.
\end{remark}

\begin{remark}
     It is also clear from the above proof that the bottleneck in reaching the exponent $\alpha(n)$ for $n=\{4, 5\}$ is the regime 
     $(qR)^{\frac{1}{3}}\leq \left(\frac{q}{R}\right)^{\frac{1}{2}}\leq \lambda\asymp |H(q; \bj)|\leq (qR)^{\frac{1}{2}}$.
    This is precisely the range of transition between the third and second-order van der Corput decay estimates, which was dealt with in the recent work \cite{chen2026sharp} of the authors with Andreas Seeger for rational points near space curves for $n=3$. We are optimistic that the methods of that paper combined with the analysis here should yield near--optimal upper bounds for rational points near non-degenerate curves in dimensions $n=4$ and $n=5$ as well. This would provide another proof of the result without using the wave packet method of \cite{gan2026sharp}. 
\end{remark}

\section{Proof of Theorem \ref{thm main counting est}: Reduction to Planar Curves}
\label{sec deduction}
Recall the nondegenerate curve $\bfg: \gl\to \R^{n-1}$ 
and its projective lift $\bfG$
from \eqref{eq G def}, and the corresponding dual manifolds $X_d(R,s)$ and  $X_1(R)$ 
from \eqref{eq def Xd}--\eqref{eq def X1}.

\subsection{A projection lemma} We begin with a lemma which reduces the problem of counting points $\bfa\in \mathbb{Z}^{n}$ near $X_d(R, s)$ to counting points $(\bfp, m_0)\in \mathbb{Z}^{d+2}$ near a projection of $X_d(R, s)$. 

\begin{lemma}
    \label{lem dim descent}
    Let $1\leq d\leq n-2$. Suppose the projection of $\bfg$ to the first $d+1$ coordinates given by $\bfh:\gl\to \mathbb{R}^{d+1}$ is 
    non-degenerate. 
Let $(\mathbf{p},m_0)
\in \mathbb{Z}^{d+1}\times \mathbb{Z}$ be non-zero. Then,  
\begin{equation}
    \label{eq dim descent}
    \#\{\mathbf{a}\in\{\bfp\}\times\mathbb{Z}^{n-d-2}\times\left\{{m_0}\right\}: \dist(\bfa, X_{d}(R, s))\lesssim \sigma\}\lesssim 1, 
\end{equation}
for all $R\gtrsim 1, s\in [R^{-2}, 1]$ 
and small $\sigma\in [0, 1]$. 
The implicit constant depends only on 
$\bfg$.
\end{lemma}
\begin{proof}
Let $\bGam:=(\bfh, 1)^{\intercal}:\gl\to \mathbb{R}^{d+2}$.
Let $c_1, \ldots, c_{d+1}$ be smooth functions so that  
\begin{equation}
    \label{eq c rep}
    (\mathbf{p}, m_0)=m_0\bGam(t)+\sum_{r=1}^{d+1} 
c_r(t)\bGam^{(r)}(t)\qquad \textrm{ for } t\in \ione.
\end{equation}
Let 
$\mathbf{a}_1, \mathbf{a}_2\in\{\bfp\}\times
\mathbb{Z}^{n-d-2}\times\left\{{m_0}\right\}$ 
be such that $\dist(\bfa_i, X_{d}(R, s))\lesssim \sigma$ for $i\in\{1, 2\}$. Then,
\[
\mathbf{a}_i= m_0\bfG(t_i)+\sum_{r=1}^{d-1}
u_{i, r}\bfG^{(r)}(t_i) + O(\sigma), 
\]
with $t_i\in \ione$ for $i=1,2$. In particular, it is true that
$$(\mathbf{p}, m_0)=m_0\bGam(t_i)+\sum_{r=1}^{d-1} 
u_{i, r} \bGam^{(r)}(t_i) +O(\sigma), \qquad i=1, 2\,.$$
Comparing the above with \eqref{eq c rep} and using the linear independence of $\bGam, \bGam^{(1)}, \ldots, \bGam^{(d+1)}$, we conclude that $\max_{i=1, 2}\max\left\{|c_{d+1}(t_i)|, |c_{d}(t_i)|\right\}\lesssim \sigma$
and $c_r(t_i)=u_{i, r}+O(\sigma)$ for $1\leq r\leq d-2$ and $i=1, 2$. Differentiating \eqref{eq c rep} yields
$$\bzero=\sum_{r=1}^{d+1} (c_{r-1}(t)+c_r'(t))\bGam^{(r)}(t)+c_{d+1}(t)\bGam^{(d+2)}(t),\qquad \textrm{ for }t\in \ione\,,$$
with $c_0(t)=m_0$. In particular, for any $\tau\in\sS_{\sigma}:=\{t\in \ione: |c_{d+1}(t)|
\lesssim \sigma\}$, we have
$$\max_{1\leq r\leq d+1} 
\vert c_{r-1}(\tau)+c_r'(\tau)\vert \lesssim \sigma. $$
Let
$Z(t):=\sum_{r=0}^{d+1}  c_r(t)\bfG^{(r)}(t)$. 
Then for any $\tau\in\sS_{\sigma}$, we conclude that
$$
Z'(\tau)=\sum_{r=1}^{d+1} 
(c_{r-1}(\tau)+c_r'(\tau))\bfG^{(r)}(\tau)
+c_{d+1}(\tau)\bfG^{(d+2)}(\tau)=O(\sigma)\,.
$$
Next, we claim
$\#\{t\in \ione:c_{d+1}(t)=s\}\lesssim_g 1$ 
uniformly when $\vert s\vert$ is small enough.
Assuming this for now allows us to decompose $\sS_{\sigma}$
into intervals 
$K_1, \ldots, K_N$, with $N$ only depending on $\bfg$, such that $|Z'(t)|\lesssim \sigma$ 
on $K_l$ for $1\leq l\leq N$.  
Recall that $t_1, t_2\in \sS_{\sigma}$. Whenever $t_1, t_2\in K$ for the same interval $K$ from this partition, then $|Z(t_1)-Z(t_2)|\lesssim \sigma$, and
$|\bfa_1-\bfa_2|\leq |Z(t_1)-Z(t_2)|+O(\sigma)=O(\sigma)$. Thus,
there are $O(1)$ choices of $\bfa_2$ with $t_2\in K$ once $\bfa_1\in K$ is fixed. Choosing for each $K_i$ one $\bfa_{1,i}$
with $t_{1,i}\in K_i$, if it exists, we conclude that
$$ \#\{\mathbf{a}\in\{\bfp\}\times\mathbb{Z}^{n-d-2}\times\{m_0\}: \textrm{dist}(\bfa, X_{d}(s))\lesssim \sigma\}\lesssim 1\,.$$

It only remains to prove that $\#\{t\in \ione:c_{d+1}(t)=s\}=O_g(1)$ 
uniformly when $\vert s\vert$ is small enough. To see this, 
we set $M(t)=(\Gamma_{i}^{(j)}(t))_{0\leq i,j\leq d+1}$.
Then, $(\mathbf{p},m_0) = M(t) \bfc(t)$ where $\bfc(t):=
(c_0(t),\ldots,c_{d+1}(t))$.
Since $M(t)$ is invertible,
$ \bfc(t)=
M^{-1}(t) (\bfp,m_0).$ 
Write 
$\boldsymbol{\xi}=(\mathbf p,m_0)\ne\mathbf 0$.
Let $\ell(t)$ be the last row of $M(t)^{-1}$, so that
$c_{d+1}(t)=\boldsymbol{\ell}(t)\cdot \boldsymbol{\xi}$. Since
$$
\boldsymbol{\ell}(t)M(t)=(0,\ldots,0,1),
$$ we have
$\boldsymbol{\ell}\,\bGam^{(j)}=0,$ for $0\le j<d+1$,
and $
\boldsymbol{\ell}\,\bGam^{(d+1)}=1.
$
Differentiating and arguing by induction on $k$
yields
\[
\boldsymbol{\ell}^{(k)}\bGam^{(j)}=0 \quad (j+k<d+2),
\qquad
\boldsymbol{\ell}^{(k)}\bGam^{(d+1-k)}=(-1)^k \quad (0\le k\le d+1).
\]
Thus the matrix
$
\bigl(\boldsymbol{\ell}^{(k)}(t)\,\bGam^{(d+1-j)}(t)\bigr)_{0\le k,j\le d+1}
$
is lower triangular with diagonal entries $(-1)^k$. It follows that
the rows $\boldsymbol{\ell}(t),\ldots,\boldsymbol{\ell}^{(d+1)}(t)$ are linearly independent. 
Let $m\leq d+2$ be so that $\xi_{m}\in \Z_{\neq 0}$,
and $\bfe_m$ be the $m$-th standard unit vector in $\R^{d+2}$. If 
 $\vert s\vert $ is small, then
$$
\mathbf v(t)=\int_0^t \boldsymbol{\ell}(u)^{\intercal}\,du - \frac{ts}{\xi_m} \bfe_m 
$$
is $d+2$-nondegenerate. 
Lemma~\ref{le number of crits uniformly bounded} in the appendix
implies 
$
(\mathbf v(t)\cdot \boldsymbol{\xi})'
=\boldsymbol{\ell}(t)\boldsymbol{\xi} - s =c_{d+1}(t)-s
$
has finitely many zeroes in $\ione$. Hence, 
the number of $s$-points of $c_{d+1}(t) $ is $O_g(1)$.
\end{proof}

\subsection{A Dual Setup for the Projected Counting Problem in $\mathbb{R}^{d+2}$}
\label{subsec setup}
We introduce an abstract set up whose relevance will become clear in the next subsection where we prove Theorem \ref{thm main counting est}. Let $\phi, f_3, \ldots, f_{d+1}\in C^{\infty}(\gl)$ be such that
$|\phi''|\asymp 1$ on $\itwo$.
Suppose the Wronskian of $1, t, \phi, f_3\ldots, 
f_{d+1}$ is invertible as a $d+2$ dimensional matrix.

Let $R\geq 1$ be an integer. Fix integers
$b_3, b_4, \ldots, b_{d+1}\in [-R, R]$. Define 
\begin{equation}
    \label{eq def H}
    H(t):=\sum_{l=3}^{d+1}b_lf_l(t),
    \quad \mathrm{and} \quad 
    \cZR:= \mathbb{Z}^3\cap[-CR, CR]^3
\end{equation} where $C>1$ is a large constant.
For $\bfp=(a, b, c)\in \cZR$, we define
\begin{equation}
    \label{eq def Fabc}
    F_\bfp(t)=F(t):=a+bt+c\phi(t)+H(t)\,\qquad \textrm{ for all } t\in \itwo.
\end{equation}
For $V\in [R^{-1}, R]$,
we want to estimate
\begin{align}
    \label{eq def 3 coeff}
    W_V:=
    \#\{\bfp\in \cZR: \exists t\in \ione 
    \textrm{ with } \vert F_\bfp(t) \vert\lesssim R^{-1},\, 
    \vert F_\bfp'(t) \vert \lesssim R^{-1}, \,  \vert F_\bfp''(t)\vert \lesssim V\}.
\end{align}
To that end, it is helpful to work with
the related dyadic count
\begin{equation}
    \label{eq def 3 coeff model}
    \widetilde{W}_v:=\#\{\bfp\in \cZR: \exists t\in \ithree \textrm{ with } \vert F_\bfp(t)\vert \lesssim \vert R^{-1}\vert, F_\bfp'(t)=0, \vert F_\bfp''(t)\vert\asymp v\},
\end{equation}
for  $v\in [R^{-1}, R]$, in a slightly
enlarged range of $t$. First, we estimate $\widetilde{W}_v$ when $v$ is large.
\begin{proposition}
    \label{prop count v big}
    Let $R^{1/3}\lesssim v\lesssim R$. Then 
    $\widetilde{W}_v\lesssim_{\eps} R^{\eps}(Rv)^{\frac{1}{2}}$ for every $\eps>0$. 
\end{proposition}
\noindent Next, we deal with the regime of small $v$ and $V$. 
We define the exceptional count
    \begin{equation}\label{def exceptional count}
         \cE(R):=\#\{\bfp\in \cZR: \exists t\in \ithree \textrm{ with } \max\{|F_\bfp(t)|,\, |F_\bfp'(t)|,\, |F_\bfp''(t)|\}\lesssim R^{-1} \}.
    \end{equation}

\begin{proposition}\label{prop count v small}
    The following statements are true for every $\eps>0$.\\
    (i) If $R^{-1} \lesssim V < 1$, then
     $W_V\lesssim_{\eps} R^{\eps}(
    R^{\frac{2}{3}}V^{\frac{4}{3}}+1) + \cE(R)$.\\
    (ii) If 
    $  1 \leq v\lesssim R^{\frac{1}{3}}$, then $
    \widetilde{W}_v\lesssim_{\eps}  R^{\frac{2}{3}+\eps}$.
\end{proposition}

Propositions \ref{prop count v big} 
and \ref{prop count v small} combined 
produce a suitable upper bound on $W_V$.

\begin{corollary}
\label{cor three}
Let $E$ be as defined in \eqref{def exceptional count}. 
Let $\eps>0$ and $R^{-1}\leq V\leq R$. Then,
\begin{equation}
\label{eq cor three count}
W_V\lesssim_\eps  R^{\frac23+\eps}
V^{\frac13}+\cE(R).
\end{equation}
\end{corollary}
\begin{proof}
Notice that \eqref{eq cor three count}
follows at once from Part (i) of Proposition \ref{prop count v small} when $R^{-1} \lesssim V<1$. 
Now assume $V \geq 1$. 
To proceed, we verify the estimate
\begin{equation}\label{eq W dyadic W tilde}
W_V\lesssim W_{1} + 
\sum_{\substack{1\leq v\leq V \\
\mathrm{dyadic}}}
\widetilde{W}_v.
\end{equation}
To bound points $\bfp\in \cZ_R$ counted by $W_V - W_{1}$, we consider $t\in \ione$ so that
$|F_\bfp(t), |F_\bfp'(t)|\lesssim R^{-1}$ and
$1\leq \vert F_\bfp''(t)\vert \lesssim V$.
Then we can perturb $t\in \ione$ by $O(R^{-1})$
to find a point $\tau = t + O(R^{-1}) \in \ithree$ so that
$\vert F_{\bfp}(\tau)\vert 
\lesssim R^{-1}$, $F_{\bfp}'(\tau)=0$ but also 
$\vert F_{\bfp}''(\tau)\vert \lesssim V$. 
Any $\bfp$ for which there exists  
$t\in \ione$ as before is counted 
by $\sum_{2^k\leq V}\widetilde{W}_{2^k}$.
Hence, \eqref{eq W dyadic W tilde} follows.
Suppose for the moment $1\leq V\lesssim R^{1/3}$.
Then Part (ii) of Proposition 
\ref{prop count v small} 
and \eqref{eq W dyadic W tilde} yield
$W_V\lesssim_\eps R^{2/3+\eps} + \cE(R)$,
proving \eqref{eq cor three count} a fortiori.
Next, let $R^{1/3}\lesssim V\lesssim R$. 
Proposition \ref{prop count v big} and estimate
\eqref{eq cor three count} at $V=1$ together imply
$$
W_V \lesssim W_1 +
\sum_{\substack{R^{1/3}\lesssim  v\lesssim V\\ \mathrm{dyadic}}}
\widetilde{W}_v\lesssim_{\eps} 
R^{2/3+\eps} + \cE(R) +
R^{\eps}(RV)^{\frac{1}{2}}.
$$
Noting that $(RV)^{\frac{1}{2}} = R^{\frac23}
V^{\frac13}(R^{-1}V)^{\frac16}
\leq  R^{\frac23}V^{\frac13}$ yields\eqref{eq cor three count}
in the present case. 
\end{proof}

\subsection{Proof of Theorem \ref{thm main counting est}}
We now derive Theorem \ref{thm main counting est} from Corollary \ref{cor three} and Lemma \ref{lem dim descent} using induction on $d$. 
We begin with the base case, $d=1$.
Using the decomposition, relabeling, rescaling
into $O(1)$ sub-intervals,
we can assume that
$\bfg(t)=(t,\phi(t),\ldots,g_n(t))$
with $\phi''\gtrsim 1$ on $\itwo$. Let 
$
\tilde{X}_{1}(R)=\{u_0(t, \phi(t), 1):t\in \ione, 
\vert u_0 \vert \lesssim R\},
$
and
$$
\tilde{C}_{1}(R):=\# \{(\bfp,m_0)\in \mathbb{Z}^{3}: 
|(\bfp,m_0)|\asymp R, \,\dist((\bfp,m_0), 
\tilde{X}_{1}(R))\lesssim R^{-1}\}.
$$
The planar rational point counting theorem of  
Vaughan--Velani \cite[Theorem 3]{vaughan2006diophantine}, 
yields $\tilde{C}_{1}(R)
\lesssim_{\nu}R^{1+\nu}$. 
By using Lemma \ref{lem dim descent} with $d=1$,
we deduce
$C_1(R)
\lesssim_{\nu} R^{1+\nu}\,.
$ 
Thus the base case, $d=1$, is verified.

Next, we establish \eqref{eq interm counting} for $2\leq d\leq n-2$, assuming it is true for $d-1$.
If $s\in (0, R^{-2}]$, then any $\bfp$ contributing to $C_d(R, s)$
satisfies 
$
\mathrm{dist}(X_{d-1}(R,1), \bfp)\lesssim R^{-1}$.
Here $X_{d-1}(R,1)$ refers to $X_1(R)$ for $d=2$.
We use the induction hypothesis 
with $s=1$ to infer $C_{d}(R, s)\leq 
C_{d-1}(R, 1)\lesssim_{\nu} R^{d-1+\nu}$.
We thus direct our attention to the case when $s\in [R^{-2}, 1]$. Using a localization argument, we can cover the set $\itwo$ by a finite number of open intervals so that on each such interval, after permuting coordinates, we may assume that
both matrices $$\left[g_{i}^{(j)}(t)\right]_{1\leq i, j\leq d} \qquad \textrm{ and } \qquad \left[g_{i}^{(j)}(t)\right]_{1\leq i, j\leq d+1}$$
are invertible. By scaling and translation, we may assume without a loss of generality that the above is true throughout $t\in \gl$. Let 
$\tilde{\bfg}:\gl\to \mathbb{R}^{d+1}$ denote the projection of $\bfg$ to the first $(d+1)$ coordinates. Set $\Tilde{\bfG}=(\tilde{\bfg}, 1)^{\intercal}$ and let
$$ \tilde{X}_{d}(s):=\left\{
\sum_{r=0}^{d-1}u_r\tilde{\bfG}^{(r)}(t):
 t\in \ione, |u_r|\lesssim R \textrm{ for } 0\leq r\leq d-2,\, |u_{d-1}|\lesssim Rs\right\}.
 $$
We apply Lemma \ref{lem dim descent} to deduce that
\begin{equation}
    \label{eq apply dim descent}
    C_d(R, s)\lesssim \#\{\bfa\in \mathbb{Z}^{d+2}:|\bfa|\asymp R,\, \mathrm{dist}(\bfa, \tilde{X}_{d}(s))\lesssim R^{-1}\}.
\end{equation}
Let $\bfa=(\bfp, m_0)\in \Z^{d+1}\times \Z$ 
be a point in the set on the right. Then,
\begin{equation}
    \label{eq a rep 1}
    \bfp=m_0\tilde{\bfg}(t_0)+\sum_{r=1}^{d-1}u_r\tilde{\bfg}^{(r)}(t_0)+O(R^{-1}).
\end{equation}
Let $\bfe_1, \dots, \bfe_{d+1}$ denote the orthogonal Frenet frame associated to the non-degenerate curve $\tilde{\bfg}(\gl)$. 
For each $t \in \gl$, there exists some 
$1 \leq k \leq d+1$ such that $\bfe_{d+1,k}(t) \neq 0$, where $\bfe_{d+1,k}(t)$ denotes the $k$th component of $\bfe_{d+1}(t)$. 
By passing to a local portion of the curve $\tilde{\bfg}$, scaling, translating and relabeling the coordinates, 
we may assume without loss of generality that $\bfe_{d+1, d+1}(t) \neq 0$ for all $t \in \gl$. 
Define $\tilde{\bfF} \colon [-2,2] \to \mathbb{R}^{d+1}$,  ${\bfF} \colon [-2,2] \to \mathbb{R}^{d+2}$ and $\tilde{\bff} \colon [-2,2] \to \mathbb{R}^{d}$ by
\begin{equation}
    \label{eq F def}
    \tilde{\bfF}(t) :=
    \frac{1}{\bfe_{d+1,d+1}(t)} \bfe_{d+1}(t), \qquad \tilde{\bfF}(t)=
     \begin{bmatrix} 
     \tilde{\bff}(t) \\ 1 
     \end{bmatrix},
     \qquad \bfF(t):=\begin{bmatrix} 
     -\tilde{\bfg}(t)\cdot \tilde{\bfF}(t)\\\tilde{\bfF}(t)
     \end{bmatrix}.
\end{equation}
Using \eqref{eq a rep 1} 
and orthogonality of $\bfe_{d+1}(t)$ to $\tilde{\bfg}^{(r)}$ 
for $r=1,\ldots,d-1$, 
we conclude that
$$\tilde{\bfF}(t_0)\cdot\left(\bfp-m_0g(t_0)\right)
=\bfF(t_0)\cdot(m_0, \bfp)\lesssim R^{-1}.$$
It follows from the Frenet-Serret equations (see \S\ref{app sec frenet frame}) that
$$\tilde{\bfF}\in \mathrm{span}\left\{ \bfe_{d+1}\right\}, \qquad \tilde{\bfF}'\in \mathrm{span}\left\{\bfe_{d}, \bfe_{d+1}\right\}, \qquad \tilde{\bfF}''\in \mathrm{span}\left\{\bfe_{d-1}, \bfe_{d}, \bfe_{d+1}\right\},$$
while
$\tilde{\bfg}'\in \mathrm{span}\left\{\bfe_{1}\right\}$ and
$ \tilde{\bfg}''\in \mathrm{span}\left\{\bfe_{1}, \bfe_{2}\right\}$.
For $d\geq 2$ and $r\in\{1, 2\}$, we thus infer
$(\tilde{\bfg}\cdot\tilde{\bfF})^{(r)}=\tilde{\bfg}\cdot\tilde{\bfF}^{(r)}$.
Using \eqref{eq a rep 1} and orthogonality of the 
$\bfe_i$ once more 
yields $\bfF'(t_0)\cdot(m_0, \bfp)\lesssim R^{-1}$ and
\begin{align}
    \label{eq deriv 1 2}
    \bfF''(t_0)\cdot(m_0, \bfp)&\lesssim |u_{d-1}| +R^{-1}\lesssim Rs+R^{-1}\lesssim Rs.
\end{align}
Using the Frenet-Serret equations, one can also show (see \S\ref{app sec frenet frame}) that 
$$\det \begin{bmatrix}
    \bfF(t) & \bfF'(t)& \ldots & \bfF^{(d+1)}(t)
\end{bmatrix}\neq 0, \qquad \textrm{ for all } t\in \itwo.$$
The above implies in particular that at least one coordinate of $\bfF$ has a non-vanishing second derivative throughout $\itwo$. By yet another localization argument, using the implicit function theorem on each chart and relabeling coordinates if need be, followed by translation and rescaling, we may assume without a loss of generality that
${\bfF}(t)=(f_{d+1}, f_d, f_{d-1}, \ldots, f_3, \phi, t, 1)$ with $\phi''\asymp 1$ for all $t\in \itwo$. 
All in all, we conclude that for any point $\bfa\in\mathbb{Z}^{d+2}$ contained in the set on the right of \eqref{eq apply dim descent}, the function
$$F_{a, b, c}(t):=a+bt+c\phi(t)+
\bfa'\cdot(f_{d+1}(t), \ldots, f_3(t))
$$ satisfies the conditions of \S\ref{subsec setup}, where the point $(a, b, c, \bfa')$ is obtained by permuting the coordinates of $\bfa$. 
Denote by $\cW$ the set of
$\bfa'\in \mathbb{Z}^{d-1}$ with $|\bfa'|\lesssim R$
so that $\mathrm{dist}((a,b,c,\bfa'), \tilde{X}_{d}(s))\lesssim R^{-1}$
for some $a,b,c\in \Z$.
Thus, applying Corollary \ref{cor three} for each fixed $\bfa\in \cW$
and summing over all such frozen coordinates, we obtain
\begin{align}
\#\{\bfa\in \mathbb{Z}^{d+2}: |\bfa|\asymp R,\, \mathrm{dist}(\bfa, \tilde{X}_{d}(s))\lesssim R^{-1}\}
\lesssim_{\eps} R^{d-1}R^{2/3+\eps}(Rs)^{1/3} +
\sum_{ \bfa' \in \cW} E_{\bfa'}(R)
\end{align}
where $E_{\bfa'}(R)$ denotes the exceptional count in 
Proposition \ref{prop count v small},
associated with the fixed coefficient vector $\bfa'$.
Any $(a,b,c,\bfa')$ contributing to $\sum_{\bfa' \in \cW} E_{\bfa'}(R)$ is counted by 
$C_{d-1}(R, 1)$. 
By the inductive assumption,
$$\sum_{\bfa' \in \cW} E_{\bfa'}(R)\lesssim C_{d-1}(R, 1)\lesssim_\nu R^{d-1+\nu}.$$
The upshot is that 
$ \#\{\bfa\in \mathbb{Z}^{d+2}: |\bfa|\asymp R,\, 
\mathrm{dist}(\bfa, \tilde{X}_{d}(s))\lesssim_\nu R^{-1}\} 
\lesssim R^{d+\nu}s^{1/3}
$.
From \eqref{eq apply dim descent}, we infer
$C_d(R, s)\lesssim_\nu R^{d+\nu}s^{1/3}$ for $s\in [R^{-2}, 1]$. This finishes the inductive step and proof. 

\section{Proof of Proposition \ref{prop count v big}}\label{sec big v}
For $\bfp=(a, b, c)\in \cZR$, recall the function $F_{\bfp}(t):=a+bt+c\phi(t)+H(t)$ from \eqref{eq def Fabc} with $H$ as in \eqref{eq def H} and $\phi''\asymp 1$ on $\itwo$. Let $$c_0(t):=-\frac{H''(t)}{\phi''(t)}. $$ Then, $c_0(t)$ is the unique $c\in \mathbb{R}$ for which $F_{a, b, c}''(t)=0$, and $F''(t)\asymp v$ is equivalent to saying that $c-c_0(t)\asymp v.$ We also let
\begin{equation}
    \label{eq def BE}
    B(t):=(k-jt)\phi'(t)+j\phi(t)-\ell, \qquad 
    E(t):=(k-jt)H'(t)+jH(t)+c_0(t)B(t)\,.
\end{equation}
Let $\chi_0, \chi_1$ be smooth, even, non-negative functions with support in $\itwo$ and $[-4, -1/4]\cup[1/4, 4]$ respectively,
which are identically equal to 1 on $\ithree$ and $[-2, -1/2]\cup[1/2, 2]$ respectively. 
For $1\leq v\leq R$ and $(j, k, \ell)\in \mathbb{Z}^3$, we define
\begin{equation}
    \label{eq def osc int}
    \cI_v^*(j, k, \ell):=v^2\int_{\R^2} 
    e\left(uvB(t)+E(t)\right) \chi_0(t)|u\chi_1(u)|\, du\, dt\,.
\end{equation}

The first step is to estimate $\widetilde{W}_v$ as an average over oscillatory integrals of the above form using repeated applications of Poisson summation formula.
Throughout what follows, let $\vartheta : \R \rightarrow \R$
be a nonnegative Schwartz function with $\vartheta = 1$ 
on $[-C_0,C_0]$
for a large constant $C_0>0$, 
and $\supp(\widehat{\vartheta})\subseteq [-1,1]$.
\begin{lemma}
    \label{lem osc est v big}
Let $1\leq v\leq R$. Then,
$$
     \widetilde{W}_v\lesssim \frac{v^2}{R}
     +\frac{1}{R}\sum_{(j, k, \ell)\neq \bzero}
     |\widehat{\vartheta}(j/R)|\,|\cI_v^*(j, k, \ell)|\,.
$$
\end{lemma}
\begin{proof}
Fix $t,c$. First solve the equation $F'(t)=0$ for $b$ and then $F(t)=0$ for $a$ to obtain
$$
  b_*(t,c)=-H'(t)-c\phi'(t),\qquad
  a_*(t,c)=tH'(t)-H(t)+c\bigl(t\phi'(t)-\phi(t)\bigr).
$$
Whenever $b=b_*(t,c)$, we have $F(t)=a-a_*(t,c)$. 
Let $\chi: \mathbb{R}\to [0, 1]$ be smooth functions with support in $\itwo$ and identically equal to $1$ on $\ithree$; and let $\chi_1:\mathbb{R}\to [0, 1]$ be a smooth, even function supported in $[-4, -1/4]\cup [1/4, 4]$  and identically equal to one on $[-2, -1/2]\cup[1/2, 2]$. Let $\vartheta$ be as defined above. We set
\[
  w(t,c)=\chi(t)\chi_1\left(\frac{c-c_0(t)}v\right),\qquad
  G_v(a,b,c)=
    \sum_{t:\,b=b_*(t,c)}w(t,c)\vartheta\!\left(R(a-a_*(t,c))\right),
\]
so that $\widetilde{W}_v\lesssim S_v:=\sum_{(a,b,c)\in \mathbb{Z}^3}G_v(a,b,c).$  We substitute $x=R(a-a_*)$ and apply Poisson summation in $a$ to obtain
$$
  S_v=\frac1R\sum_{j\in \mathbb{Z}}\widehat\vartheta(j/R)
             \sum_{b,c\in \mathbb{Z}} \sum_{t:\,b=b_*(t,c)}w(t,c) e(-ja_*(t,c)).
$$
Set $ K_j(b,c)=\sum_{t:\,b=b_*(t,c)}w(t,c) e(-ja_*(t,c))$. Next, for each fixed $j$ and $c$, Poisson summation in $b$ yields  
$$\sum_{b\in\mathbb{Z}} K_j(b,c)=\sum_{k\in \Z}\int_{ \mathbb{R}}K_j(y,c)\, e(-ky)\,dy\,.$$
We calculate
$
  \partial_t b_*(t,c)=-H''(t)-c\phi''(t)=-(c-c_0(t))\phi''(t),
$
which is $ \asymp v$ throughout $t\in \supp(w)$. 
Thus, the inverse branches of the map $b=b_*(t,c)$ 
are smooth and compactly supported. Substituting $b=b_*(t,c)$ on each such inverse branch taking the Jacobian of $b_*(t,c)$ into account and summing over these branches yields
$$
 \int_{ \mathbb{R}}K_j(y,c)\, e(-ky)\,dy
 =\int_\R w(t,c)\left|(c-c_0(t))\phi''(t)\right|\,
        e\!\left(-ja_*(t,c)-kb_*(t,c)\right)\, dt .
$$
Finally, we Poisson sum over $c\in\Z$. With $a_*,b_*$ evaluated at $(t,c)$, this yields
\begin{align*}
 S_v
 &=\frac1R\sum_{(j,k,\ell)\in \mathbb{Z}^3}\widehat\vartheta(j/R)
 \iint_{\R^2} w(t,c)\left|(x-c_0(t))\phi''(t)\right|e(-ja_*(t, x)-kb_*(t, x)-\ell x)\,dx\,dt .
\end{align*}
Substituting the definition of $a_*(t, x)$ and $b_*(t, x)$, we can rewrite the phase function as
$$
jH(t)+(k-jt)H'(t)+x\left(j\phi(t)+(k-jt)\phi'(t)-\ell\right)=E(t)+(x-c_0(t))B(t).
$$
with
$$
 B(t)=(k-jt)\phi'(t)+j\phi(t)-\ell,\qquad
 E(t)=j\bigl(H(t)-tH'(t)\bigr)+kH'(t)+c_0(t)B(t).
$$
We substitute $x=c_0(t)+vu$ and note that, for a fixed $t$, we have $dx =v\,du$ and
$\lvert(x-c_0)\phi''\rvert=v\lvert u\phi''\rvert$. The upshot is
$ \widehat {G_v}(j,k,\ell)=R^{-1}
\widehat\vartheta(j/R)\,\cI^*_v(j,k,\ell),
$
where $\cI_v^*(j, k, \ell)$ is as defined in \eqref{eq def osc int} with $\chi_0(t)=\chi(t)|\phi''(t)|$. For $(j,k,\ell)=(0,0,0)$, both $B$ and $E$ vanish. Therefore
$
  |\widehat G_v(0,0,0)|
  \lesssim\frac{v^2}{R}.
$
We conclude that
\begin{equation}\label{eq interm upper bound}
 \widetilde{W}_v \lesssim S_v=\sum_{(j, k, \ell)\in\mathbb{Z}^3} \widehat {G_v}(j,k,\ell)\lesssim \frac{v^2}{R}
 +\frac1R\!\!\sum_{\substack{(j,k,\ell)\in \mathbb{Z}^3\\(j,k,\ell)\ne \bzero}}|\widehat\vartheta(j/R)|\,\left|\cI^*_v(j,k,\ell)\right|.
\end{equation}
\end{proof}

It is helpful to think of $B(t)$ as the phase function, while $e(E(t))$ should be thought of as a perturbation which will be clubbed with the amplitude in the analysis of the oscillatory integral $\cI^*_v(j, k, \ell)$. Note that $B(k/j)=j\phi(k/j)-\ell$. Hence the size of $B(k/j)$ detects how close the rational point $(k/j, \ell/j)$ is to the planar curve $\{(t, \phi(t)): t\in [-2, 2]\}$. 
Let $C_2>1$ be a sufficiently large constant to be fixed later. We define 
\begin{equation}
        \label{eq def D0}
        D_0(\bfp):=|B(k/j)|=|j\phi(k/j)-\ell|
        \quad \mathrm{for} \quad \bfp=(j, k, \ell) \textrm{ with } \vert k \vert \leq C_2\vert j\vert \neq 0.
    \end{equation} 
(We can smoothly extend $\phi$ to the larger interval $[-C_2, C_2]$, if need be, while taking care that $\phi''\asymp 1$ remains valid to make sure that $\phi(k/j)$ is well-defined.) The following sub-level estimates for $B(t)$ shall be useful in the arguments to follow.

\begin{lemma}
\label{lem B sublevel}
For $\bfp=(j, k, \ell)$
with $|\bfp|\asymp |j|\asymp J$ and $|k|\leq C_2|j|$, let $D_0(\bfp)=D_0$ be as in \eqref{eq def D0}. Then,

(i) 
$\left|\left\{t\in \itwo: |B(t)|\leq U\right\}\right|\lesssim U^{\frac{1}{2}}J^{-\frac{1}{2}}$ for any $U\geq D_0$.

(ii) Let
    \begin{equation}
        \label{eq B' level set}
        \cS_{B'}:=\{t\in \itwo: |B'(t)|\asymp \sqrt{D_0J}\}\,.
    \end{equation}
    Then for any $X>0$, 
    \begin{equation}
        \label{eq sub est 2}
        |\{t\in \cS_{B'}: |B(t)|\leq X\}|\lesssim \frac{X}{\sqrt{D_0J}}.
    \end{equation}
    (iii) There exist constants $\upsilon_1, \upsilon_2>0$ so that
    \begin{equation}
        \label{eq D containment}
        \{t\in \itwo: |B(t)|\leq \upsilon_1 D_0\}\subset \cS_{B'}\subset \{t\in \itwo: |B(t)|\leq \upsilon_2 D_0\}
    \end{equation}
\end{lemma}
\begin{proof}
    Since $B'(t)=(k-jt)\phi''(t)$, it follows that $B'(k/j)=0$ and
    \begin{equation}
        \label{eq B' est}
        |B'(t)|=|j(t-k/j)\phi''(t)|\asymp J|(t-k/j)|\,.
    \end{equation}
Using the mean value theorem, we see that
 \begin{equation}
        \label{eq B est}
|B(t)-B(k/j)|
=\left|\int_{k/j}^t B'(x)\, dx\right|=\left|j\int_{k/j}^t (k/j-x)\phi''(x)\, dx\right|\asymp J|t-k/j|^2.
\end{equation}
In particular, for $t$ with $|B(t)|=U\geq D_0$, 
we apply triangle inequality to see
$$J|t-k/j|^2\lesssim U, \textrm{ or } |t-k/j|\lesssim U^{\frac{1}{2}}J^{-\frac{1}{2}}\,.$$
The first sub-level estimate follows. As for the second part, since $B(t)$ has a unique critical point $k/j$ in $\itwo$, we can decompose the set $\{t\in \cS_{B'}: |B(t)|\leq X\}$ into at most two intervals. Let $t_1, t_2$ be points in one such interval $K$. By the mean value theorem again, we have
$$X\gtrsim |B(t_1)-B(t_2)|\asymp \sqrt{D_0J}|t_1-t_2|,$$ which tells us that $\textrm{diam}(K)\lesssim \frac{X}{\sqrt{D_0J}}$. This implies the second sub-level estimate.

To see \eqref{eq D containment}, let $t\in \itwo$ be such that $|B(t)|\leq \upsilon_1 D_0$ with $\upsilon_1\leq 1/4$. From \eqref{eq B est} and \eqref{eq B' est}, it follows that $$J|t-k/j|^2\asymp D_0, \qquad |B'(t)|\asymp\sqrt{{D_0}{J}},$$and therefore $t\in \cS_{B'}$ for sufficiently small $\upsilon_1$. Similarly, for any $t\in \itwo$ with $|B'(t)|\asymp\sqrt{D_0J}$, we can use \eqref{eq B' est}, the second order Taylor's expansion for $B(t)$ around $k/j$ and the fact that $|B''|\lesssim J$ to conclude
$|B(t)|\lesssim |B(k/j)|+J|t-k/j|^2\lesssim D_0\,.$
This implies the second containment for a sufficiently large $\upsilon_2$.
\end{proof}
We now begin estimating $|\cI_v^*(j, k, \ell)|$. 
\begin{lemma}
\label{lem osc est}
Let $R^{\frac{1}{3}}\lesssim v\lesssim R$ and $\eps>0$. Let $\bfp=(j, k, \ell)\in \mathbb{Z}^3$ be such that $|\bfp|\asymp J\leq R$ and let $D_0(\bfp)=D_0$ be as in \eqref{eq def D0} whenever $|k|\leq C_2|j|$.

(i) Let $|\bfp|\asymp |j|$ and $|k|\leq C_2|j|$. Then $$\cI_v^*(j, k, \ell)\lesssim_{\eps} \frac{R^{\eps}v^{3/2}}{\sqrt{J}}, \qquad \textrm{ for } D_0\leq R^{\eps}v^{-1}\,.$$

(ii) Let $N>1$.  Let $|\bfp|\asymp |j|$ and $|k|\leq C_2|j|$. 
For $R^{\eps}v^{-1}<D_0\leq J $, we have 
\begin{equation}
    \label{eq osc est}
    \cI_v^*(j, k, \ell)\lesssim_{\eps, N} \frac{v}{\sqrt{JD_0}}
\left(\left(1+{vD_0}\right)^{-N}+\left(1+\frac{v^2\sqrt{JD_0}}{R}\right)^{-N}\right)
.
\end{equation}
(iii) There exists a constant $C_0>1$ such that for $C_2 \vert j \vert < \vert k \vert \asymp J$ and every $A\geq 1$, we have 
\begin{equation}
    \label{eq osc est k large}
    \cI_v^*(j, k, \ell)\lesssim_{\eps, A} R^{-A},
    \qquad \mathrm{provided} \quad v^2 J>R^{1+\eps}.
\end{equation}
\end{lemma}
\begin{proof}
    Let $\zeta$ be a smooth cutoff, supported in $[-2,2]$ and equal
    to $1$ on $[-1,1]$. Put
    $a_0(t):=\chi_0(t)[1-\zeta(R^{-\eps}vB(t))]$
    where $\chi_0$ is defined just before \eqref{eq def osc int}. 
    Then $|B(t)|\geq R^\eps v^{-1}$ on $\supp\,a_0$. 
    We upper bound $\cI_v^*(j, k, \ell)$ by a constant times
    \begin{align*}
        \left|v^2\int_{\R} e\left(E(t)\right) a_0(t)\int_{\R}e\left(uvB(t)\right)
        |u|\chi_1(u)\, du\, dt \right|
        +v^2|\{t\in \itwo: |B(t)|\leq R^{\eps}v^{-1}\}|\,.
    \end{align*}
    Repeated integration by parts in the $u$ variable bounds
    the first term.
    The first part of Lemma \ref{lem B sublevel} estimates
    the second term on the right. 
    For sufficiently large $N\geq 1$, this yields
    $$\cI_v^*(j, k, \ell)\lesssim_N v^2\left(R^{-N\eps}+R^{\eps}(Jv)^{-1/2}\right)\lesssim \frac{R^{\eps}v^{3/2}}{\sqrt{J}}.$$ 

    We now turn to the proof of \eqref{eq osc est} in the range $R^{\eps}v^{-1}<D_0\leq J $. We use repeated integration 
    by parts in both the $t$ and $u$ variables in combination 
    with the sub-level set estimate on $B(t)$. 
    Let $\chi_2: \R\rightarrow [0,1]$ be a smooth function
    whose support is in $\{t\in \R: \rho< \vert t \vert < 2\rho \}$
    for some $\rho>0$.
    Let $a_1(t):=\chi_0(t)\chi_2((D_0J)^{-1/2}B'(t))$
    so that by \eqref{eq D containment}, for sufficiently small
    $\rho$, we have $ \supp\, a_1 \subseteq \cS_{B'}$ and 
    $|B(t)|\gtrsim D_0$ on the support of $\chi_0-a_1$. Let $\chi_3(u) = \vert u \vert \chi_1(u)$, and recall $\chi_1=0$ near $0$. We decompose
    \begin{align}
    \label{eq ibp main}
        |\cI_v^*(j, k, \ell)|&\leq \left|v^2\int_{\R} e\left(E(t)\right) (\chi_0(t)-a_1(t))\int_{\R}e\left(uvB(t)\right)
        \chi_3(u)\, du\, dt \right|\nonumber\\
        &+\left|v^2\int_{\R} e\left(E(t)\right) a_1(t)\int_{\R}e\left(uvB(t)\right)\chi_3(u)\, du\, dt \right|.
    \end{align}
    Repeated integration by parts in $u$, for any $N\geq 1$ and $M\geq 10\eps^{-1}$, implies the first term 
    \begin{equation}
        \label{eq ibp main 1}
        \lesssim_{\eps, N}v^2 (1+vD_0)^{-(M+N)}
        \lesssim v^2 R^{-M\eps}(1+vD_0)^{-N}
        \lesssim \frac{1}{v\sqrt{JD_0}}(1+vD_0)^{-N}.
    \end{equation}
    To estimate the second term, we shall use repeated integration by parts in both $u$ and $t$.
    The following estimates shall be useful:
    \begin{itemize}
        \item On the support of $a_1$, $|vB'(t)|\asymp v\sqrt{D_0J}$ and $|vB^{(r)}(t)|\lesssim_r vJ$ for all $r\geq 2$.
        \item For each $r\geq 0$, we have $$|a_1^{(r)}(t)|\lesssim_{r}\left({J}^{\frac{1}{2}}D_0^{-\frac{1}{2}}\right)^r, \qquad \left|c_0^{(r)}(t)\right|\lesssim_r R.$$
    \end{itemize}
    
    We calculate $E'(t)=(k-jt)H''(t)+c_0(t)B'(t)+c_0'(t)B(t)=c_0'(t)B(t)$. Thus,
        \begin{align}
        &\frac{d}{dt}e\left(E(t)\right)\int_{\R} e\left(uvB(t)\right) \chi_3(u) du  =\frac{e\left(E(t)\right)c_0'(t)}{v}  \int_{\R} \frac{\partial}{\partial u}e\left(uvB(t)\right)\chi_3(u)\, du \\
        &=-\frac{e\left(E(t)\right)c_0'(t)}{v} 
        \int_{\R} 
        e\left(uvB(t)\right)\chi_3'(u)\, du .
        \label{eq u absorb trick}
        \end{align}
    
We use $N$-fold integration by parts in $t$ as formalized in Lemma \ref{lem partial}, with phase function $\psi(t)=uvB(t)$ and amplitude $h(t)=e\left(E(t)\right) a_1(t)$. Each differentiation of $e\left(E(t)\right)$ produces the term $-c_0'(t)B(t)$. The term $B(t)$ can be absorbed by integrating by parts in $u$ as carried out in \eqref{eq u absorb trick}, which also gains us a factor of $v^{-1}$. Thus, every derivative of $e\left(E(t)\right)$ incurs a cost of $v^{-1}|c_0^{(r)}|\lesssim v^{-1}R$, while every derivative of $a_1(t)$ loses a factor of $J^{\frac{1}{2}}D_0^{-\frac{1}{2}}$. Supplementing this $N$-fold integration by parts by another $M$-fold integration by parts in $u$, and using Lemma \ref{lem partial}, we estimate 
the last term in \eqref{eq ibp main} by $O_{M,N}(1)$ many terms of the form
\begin{equation}
    \label{eq ibp main 2}
   \min\left\{1, \frac{1}{(v\sqrt{D_0J})^{N}}\left(\frac{R}{v}+\sqrt{\frac{J}{D_0}}\right)^{\kappa_0} \left(\frac{vJ}{v\sqrt{D_0J}}\right)^L\right\}\int_{\substack{t\in \cS_{B'}:\\
   |B(t)|\lesssim D_0}}v^2\left({1+v|B(t)|}\right)^{-M}\, dt,
\end{equation}
where $\kappa_0>1$ and $L\geq 0$ are integers with $\kappa_0+L\leq N$.
Here we used \eqref{eq D containment} which says $\cS_{B'}\subset\{t\in\itwo: |B(t)|\lesssim D_0\}$. The expression outside the integral can be estimated as
\begin{equation}
 \lesssim \min\left\{1, \frac{(v^{-1}{R})^N+(J^{\frac{1}{2}}D_0^{-\frac{1}{2}})^N}{(v\sqrt{D_0J})^{N}}\right\} \lesssim \left(1+\frac{v^2\sqrt{JD_0}}{R}\right)^{-N}+\left(1+{vD_0}\right)^{-N}.
 \label{eq int out}
\end{equation}
To estimate the integral in \eqref{eq ibp main 2}, we dyadically decompose the set $\{t\in \cS_{B'}:|B(t)|\lesssim D_0\}$ into unions of sets of the form
$$
\{t\in \cS_{B'}:|vB(t)|\leq 2\}
\cup 
\bigcup_{i=1}^{C\log{vD_0}}\{t\in \cS_{B'}: 
2^{i}\leq |vB(t)|\leq 2^{i+1}\},$$
and use \eqref{eq sub est 2} to estimate their size. Choosing $M>2$, we conclude
$$v^2\int_{\substack{t\in \cS_{B'}:\\
|B(t)|\lesssim D_0}}
\left(\frac{1}{1+v|B(t)|}\right)^{M}\, dt\lesssim v^2\cdot\frac{v^{-1}}{\sqrt{JD_0}}=\frac{v}{\sqrt{JD_0}}.$$
Combining \eqref{eq ibp main}, \eqref{eq ibp main 1}, \eqref{eq ibp main 2}, \eqref{eq int out} with the above estimate, we obtain \eqref{eq osc est}. 

To see \eqref{eq osc est k large}, we first note that $B'(t)\gtrsim |k|\asymp J$ throughout $t\in \itwo$ whenever $C_2 \vert j \vert < \vert k\vert $ for a sufficiently large $C_2$. We argue in a similar way as for part (ii), by using $N$-fold integration by parts in $t$, with phase function $\psi=uvB(t)$ and amplitude $h(t)=e\left(E(t)\right) \chi_0(t)$. We use  \eqref{eq u absorb trick} again to handle derivatives of $E(t)$, while noting that $|\chi_1^{(r)}(t)|\lesssim_r 1$ for all $r\geq 0$. Using Lemma \ref{lem partial}, we can bound 
$   |\cI_v^*(j, k, \ell)|\lesssim_{N}(vJ)^{-N}\left(v^{-1}{R}\right)^{N} v^2 \lesssim v^2 R^{-\eps N}.$
Choosing $N>10A\eps^{-1}$ and recalling that $v\leq R$ yields \eqref{eq osc est k large}.
\end{proof}

\begin{corollary}
\label{cor rapid decay}
If $D_0>R^{\eps}v^{-1}$ and 
$v^2\sqrt{JD_0}>R^{1+\eps}$, then
$\cI_v^*(j, k, \ell)$ decays rapidly. 
In particular, the conditions
$D_0>R^{\eps}v^{-1}$ and $J > J_1:=
v^{-3} R^{2+\varepsilon}$ imply 
$\cI_v^*(j, k, \ell)\lesssim_{A} R^{-A}$. 
Moreover, for each $J$, we have 
for $D_0\geq D_1(J):=R^{2+2\eps}J^{-1}v^{-4}$
also that $\cI_v^*(j, k, \ell)\lesssim_{A} R^{-A}$.
\end{corollary}

The contribution from $|(j, k, \ell)|\gtrsim R$ or $|\ell|$ being somewhat larger
than $|(j, k)|$ in \eqref{eq interm upper bound} is negligible for  large $v$, as the following lemma shows.
\begin{lemma}
\label{lem jkl R}
Let $C_0, C_1>1$ be large constants. 
Let $R^{1/3}\leq v \lesssim R$. For every $A>1$, then
$$
\sum_{\substack{(j,k,\ell)\in 
\mathbb{Z}^3\\ \max\{\vert j\vert, |k|, |\ell|\}>C_0 R}}
|\widehat\vartheta(j/R)|\,\left|\cI^*_v(j,k,\ell)\right|
+
\sum_{\substack{(j,k,\ell)\in 
\mathbb{Z}^3\\C_1|(j, k)|<|\ell|\leq C_0R}}
|\widehat\vartheta(j/R)|\,\left|\cI^*_v(j,k,\ell)\right|
\lesssim_A R^{-A}.
$$
\end{lemma}
\begin{proof}
Let $A>1$. Since $\supp(\widehat{\vartheta})\subseteq [-1,1]$,
only $\vert j \vert \leq R$ contribute to the series. 
Suppose
$\vert k \vert \geq C_0 R$.
As before, we have
$B'(t)=(k-jt)\phi''(t)\asymp k-jt$
and 
$E'(t)=c_0'(t)B(t)$.
Integration by parts in $u$ 
(or alternatively, using \eqref{eq u absorb trick} as in the proof of Lemma \ref{lem osc est}), ensures 
that we can confine our attention to $B(t)\lesssim 1$.
Thus, we conclude
$\partial_t (uvB(t)+E(t))\gtrsim \vert k \vert v$.
Hence, an integration in parts in $t$
gains a factor of $O_A( (v \vert k \vert)^{-A})$.
When $ \vert \ell \vert \geq C_0 \vert (j, k)\vert $,
then we gain a factor of 
$O_A( \vert \ell \vert^{-A})$ 
from integrating in parts 
by $u$ since there $B(t)\gtrsim \vert \ell \vert$.
Summing these estimates through dyadic 
ranges implies the desired estimate. 

\end{proof}

\noindent We now have all ingredients in place to prove Proposition \ref{prop count v big}.
\begin{proof}[Proof of Proposition \ref{prop count v big}]
    Denote by $\bfp$ vectors $(j, k, \ell)\in \bZ^3$. 
    For $R,\Delta>0$, define
    $$N(\Delta, J):=\#\{\bfp=(j, k, \ell)\in \mathbb{Z}^3: |\bfp|\asymp |j|\asymp J, \,|D_0(\bfp)|=|j \phi(k/j)-\ell |\leq \Delta\}\,.$$
    Since $|\phi''|\asymp 1$, we know from
    \cite[Theorem 3]{vaughan2006diophantine} that
    \begin{equation}
    \label{eq planar ct}
     N(\Delta, J)\lesssim_{\phi, \eps}\Delta J^2+ J^{1+\eps}   
    \end{equation}
    for every $\eps>0$.
    We use Lemmas \ref{lem osc est v big} and \ref{lem jkl R} 
    to estimate
    \begin{equation}\label{eq upper bound Wv}
        \widetilde{W}_v\lesssim \frac{v^2}{R}+
        \frac{1}{R}\sum_{\substack{1\leq J\leq R\\J \textrm{dyadic}}}\,\,
        \Bigg(
        \sum_{|\bfp|\asymp J \asymp \vert j \vert}+
        \sum_{|\bfp|\asymp J \asymp \vert k \vert}
        \Bigg)
        |\cI^*_v(\bfp)|.
    \end{equation}
    By \eqref{eq osc est k large} and the trivial
    estimate 
    $ |\cI^*_v(\bfp)|\lesssim v^2$, 
    we infer that the second sum is
    $$
    \lesssim_{\eps, A} R^{-A}+ 
        \frac{1}{R}\sum_{\substack{1\leq J\leq R\\J \textrm{dyadic}}}\,\,
        \sum_{\substack{|\bfp|\asymp \vert k \vert< \frac{R^{1+\eps}}{v^2} 
        }}v^2
        \lesssim
        R^{-A}+ 
        R^{-1} (\log R) 
        \Big(\frac{R^{1+\eps}}{v^2}\Big)^{3} v^2.
    $$
    Therefore, the second sum
    on the right of \eqref{eq upper bound Wv}
    is $\lesssim_{A,\varepsilon} R^{2+4\varepsilon}v^{-4}$
    which is $O(R^{4\eps}\sqrt{Rv})$ 
    for $R^{1/3}\lesssim v \lesssim R$. Next, we deal with the 
    first sum on the right of \eqref{eq upper bound Wv}.
    Using Lemma \ref{lem osc est}, we estimate the first 
    sum further by
      \begin{equation}
      \label{eq est1}
       \frac{1}{R}\sum_{\substack{1\leq J\leq R\\J \textrm{dyadic}}}\,\,\bigg(N(R^{\eps}v^{-1}, J)v^{3/2}J^{-1/2}+\sum_{\substack{R^{\eps}v^{-1}\leq \Delta\leq J\\ \Delta \textrm{ dyadic}}}\sum_{\substack{|\bfp|\asymp J\\ D(\bfp)\asymp \Delta}}|\cI^*_v(\bfp)|\,\bigg)\,.    
      \end{equation}
    In view of \eqref{eq planar ct}, the first term contributes 
    at most a constant (depending on $\eps$) times
    \begin{align*}
    &\frac{1}{R}\sum_{\substack{1\leq J\leq R\\J \textrm{dyadic}}}\,\, (R^{\eps}v^{-1} J^2+ J^{1+\varepsilon})v^{3/2}J^{-1/2}
     = 
    \frac{1}{R}\sum_{\substack{1\leq J\leq R\\J \textrm{dyadic}}}\,\, 
    (R^{\eps}v^{1/2} J^{3/2}+ v^{3/2}J^{1/2+\varepsilon})\\
    & \lesssim 
    \frac{1}{R} ( v^{1/2} R^{3/2+\eps} +  v^{3/2}R^{1/2+\varepsilon})
     =
    R^{\varepsilon}(\sqrt{vR} +  v^{3/2}R^{-1/2}).
    \end{align*}
    Thus, the right hand side is $O(R^{\varepsilon} \sqrt{vR})$.
We now estimate the second term in \eqref{eq est1}. 
We appeal to Corollary \ref{cor rapid decay} 
(and its notation) to conclude that $\cI^*_v(\bfp)\lesssim_{\eps, A} R^{-A-10}$ for $J>J_1$ and $\Delta>D_1(J)$; and use \eqref{eq planar ct} in the range $J\leq J_1$, to bound this term by a constant times
\begin{align*}
&\frac{1}{R}\sum_{\substack{1\leq J\lesssim \min(J_1,R)
\\J \textrm{dyadic}
}}\,\sum_{\substack{R^{\eps}v^{-1}\leq \Delta\leq D_1(J)\\\Delta \textrm{ dyadic}}}(\Delta J^2+J^{1+\eps})\frac{v}{\sqrt{\Delta J}}+O(R^{-A})\\
&\lesssim \frac{1}{R}\sum_{\substack{1\leq J
\lesssim \min(J_1,R)
\\J \textrm{dyadic}}}\,(D_1(J))^{1/2}J^{3/2}v+\frac{v^{3/2}\min(J_1,R)^{1/2+\eps}}{R}\lesssim\frac{R^{1+\eps}J_1}{Rv}+v^{3/2}R^{-1/2+\eps}\\
&\leq \frac{R^{2+2\eps}}{v^4}+R^{\eps}\sqrt{vR}\lesssim R^{2\eps}\sqrt{vR}\qquad \textrm{ for } v>R^{1/3}.
\end{align*}
All in all,
$\widetilde{W}_v\lesssim_{\eps} \frac{v^2}{R}+R^{4\eps}\sqrt{Rv}\lesssim R^{4\eps}\sqrt{Rv}\,.$
Replacing $\eps$ by $\eps/4$ finishes the proof.
\end{proof}

\section{Proof of Proposition \ref{prop count v small}}\label{sec small v}

Recall the function $F_{\bfp}(t)=a+bt+c\phi(t)+H(t)$ from \eqref{eq def Fabc}. Given a sub-interval $J\subseteq [-2, 2]$, we define the localized 
count 
\begin{equation}\label{def local W count}
    Y_v(J):=
    \#\{\bfp=(a, b, c)\in  \cZR: \exists 
    t\in J \textrm{ with } F_{\bfp}(t),\, F_{\bfp}'(t)\lesssim R^{-1}, 
    F_{\bfp}''(t)\asymp v\}.
\end{equation}
Solving the equations $F''(t)=0 $ and 
$F'(t)=0$ to determine $b$ and $c$, with $t$
being still a variable, gives rise to the smooth maps
\begin{equation}
    \label{eq bc}
    c_0(t)=-H''(t)/\phi''(t), \qquad b_0(t):=-H'(t)-c_0(t)\phi'(t).
\end{equation}
Recall also that $F''(t)\asymp v$ is equivalent to saying that $c-c_0(t)\asymp v.$ Let $v_i=(f_i''/\phi'')'$ for $3\leq i\leq d+1$, so that
$$
c_0'=-\sum_{i=3}^{d+1}b_i v_i,\qquad \textrm{ with }
W(v_3,\ldots,v_{d+1})
=\frac{W(1,t,\phi,f_3,\ldots,f_{d+1})}{(\phi'')^d}\neq0.
$$
Thus, we can apply the second part of Lemma~\ref{le number of crits uniformly bounded} to $c_0'=-\sum_{i=3}^{d+1}b_i v_i$ to conclude the following. For each dyadic $1\leq L\lesssim R$, we can cover
\begin{equation}\label{eq decom J dyadic L}
J_L:=\{t\in [-2,2]: \vert c_0'(t)\vert 
\asymp L\}\subseteq \bigcup_{\ell} 
J_{L,\ell},
\end{equation}
where the number of intervals $J_{L,\ell}$ on the right is uniformly bounded, independently of $L$. Let $
J_{\leq 1}:=[-2,2] \setminus (J_{1}\cup J_{2}
\cup J_{4}\ldots)
$ be the set of all $t\in [-2, 2]$ with $|c_0'(t)|\leq 1$.
We can bound
\begin{equation}\label{eq dec W tilde}
\widetilde{W}_{v}\leq
Y_{v}(J_{\leq 1})+
\sum_{1\leq k \lesssim \log R}
Y_{v}(J_{2^k}).
\end{equation}

Each $Y_{v}(J_{2^k})$ 
will be bounded in terms of the number of
integer points close to certain planar curves. More specifically, 
for a compact interval $I\subseteq \R$
and a smooth $g: I\rightarrow \R$, we define
\begin{equation}\label{def count integer planar}
K(g,\Delta, I):=\#\{(b,c)\in\Z^2: c\in I, \, \vert g(c)-b\vert 
\leq \Delta\}.
\end{equation}
The following lemma bounds the localized 
$Y_v$ in terms of $K(g,\Delta)$.
\begin{lemma}\label{le bound W via K}
$Y_{v}(J)$ 
be as in \eqref{def local W count} and $J_{L,\ell}, J_{\leq 1}$
be as defined in \eqref{eq decom J dyadic L}. 
\\
\noindent (i) Let $L\lesssim 1$. Then,
$Y_{v}(J_{L,\ell}) \lesssim 1+v^2$ and $Y_{v}(J_{\leq 1})\lesssim 1+v^2$.\\

\noindent (ii) There exists a large constant $\kappa>1$ such that the following is true. Let $L\gtrsim 1$.
Then, there exists an interval $I_{L,\ell}$ 
of length $\asymp L$ and a smooth function
$g_{L,\ell}: I_{L,\ell} \rightarrow \R$
with $g_{L,\ell}''(x)\asymp 1/L$ on $I_{L,\ell}$
so that 
$$Y_{v}(J_{L,\ell})
\lesssim K\Big(g_{L,\ell},
\frac{\kappa}{R}+\frac{v^2 \kappa}{L}, I_{L,\ell}\Big)+
1+ v^2.
$$
\end{lemma}
\begin{proof}
For the moment, let $J\in\{J_{L,\ell},J_{\leq 1}\}$.
Suppose $\bfp=(a,b,c)$ is counted by $Y_{v}(J)$. 
By Lemma \ref{le number of crits uniformly bounded}, $c_0'$ has $O(1)$ many zeros on $J$.
It follows that $J$ can be decomposed into $O(1)$ many subintervals, on which $c_0$ is strictly monotonic. 
Hence, $F_{\bfp}''(t)= c\phi''(t) + H''(t)=
\phi''(t)(c - c_0(t))$ has at most $O(1)$ zeros 
on $J$.
By Rolle's theorem, 
the set $\{t\in J_{\ell, L}: |b+c\phi'(t)+H'(t)|
\lesssim R^{-1}\}$ can be decomposed into $N=O(1)$ 
many sub-intervals $I_{1},\ldots, I_{N}$, 
uniformly in $b,c\in\Z$. For a fixed choice of 
$(b, c)\in \mathbb{Z}^2$, let 
$a_1, a_2\in \mathbb{Z}$ be such that 
$\max_{i=1, 2}\left\{|F_{\bfp_i}(t_i)|, 
|F'_{\bfp_i}(t_i)|\right\}\lesssim R^{-1}$ with 
$t_1, t_2\in I_k$ and $\bfp_i=(a_i, b, c)$. Then 
$$
|a_1-a_2|=|F_{\bfp_1}(t_1)-F_{\bfp_2}(t_1)|\lesssim 
|F_{\bfp_1}(t_1)-F_{\bfp_2}(t_2)|+R^{-1}|t_1-t_2|
\lesssim R^{-1}.
$$
Thus $a_1=a_2$. Summing over $N$ choices of $k$, we conclude that for each fixed $(b, c)$, there are $O(1)$ choices of $a$ for which $(a, b, c)$ is counted by $Y_{v}(J)$. 

Next, we determine the number of points $(b,c)$ for which 
$\bfp=(a, b, c)$ is counted by $Y_{v}(J)$ for some $a\in\mathbb{Z}$. In which case, 
there exists $\tau \in J$ with $F_{\bfp}'(\tau)\lesssim R^{-1}$ and $F_{\bfp}''(\tau)\asymp v$. 
Consider the curve $\cC_{J}$ parametrized by 
$ J\ni t\mapsto (b_0(t),c_0(t))$.
Since
$b = b_0(t) - \phi'(t)\bigl(c-c_0(t)\bigr) 
+ F_{\bfp}'(t),$
we can estimate
\begin{equation}\label{eq graph inclusion}
\dist((b,c),\cC_{J})\leq \Vert (b,c) -
(b_0(\tau),c_0(\tau)) \Vert_2 \lesssim |b-b_0(\tau)|+|c-c_0(\tau)|\lesssim v+R^{-1}.
\end{equation}

In the case $L\lesssim 1$, since $|c_0'|+|b_0'|\lesssim 1$, the curve $\cC_{J}$ is contained in a union of $O(1)$ many bounded 
boxes. Thus, the number of integer points $(b,c)$
at distance $O(v)$ is at most $O(1+v^2)$. This takes care of the regime $L\lesssim 1$ from part (i).

Let $L\gtrsim 1$, and $J=J_{L,\ell}$.
As $c_0'(t) \asymp L$, after swapping the coordinates, we can
re-parametrize $\cC_{L,\ell}$ to be the graph of 
$g(x)=(b_0\circ c_0^{-1})(x)$
on the interval $I_{L,\ell}':=c_0(J_{L,\ell})$ with $|I_{L,\ell}|\asymp L$.
Further,
$g'(c_0(t))=-\phi'(t)$,
and
$$
g''(c_0(t))=-\frac{\phi''(t)}{c_0'(t)}.
$$
In particular, $|g''| \asymp L^{-1}$ throughout $I_{L,\ell}$. 
Let $C_1>0$ be a large constant. 
We extend $g$ smoothly to an interval $I_{L,\ell}$ 
of length $C_1 L$  which contains $I_{L,\ell}'$ 
so that $g''\asymp 1/L$ on $I_{L,\ell}$. 
If $v>L$, then $\cC_{J}$
is contained in a box of side-length $L$ and in a $v$-neighborhood
of $\cC_{J}$ there are at most a constant times $(v+L)^2=O(v^2)$
many integer points $(b,c)$. Now, let $v\leq L$. 
Then, \eqref{eq graph inclusion} implies 
$c\in I_{L,\ell}$.
Next, we write $c= c_0(\tau)+h$ with $h=O(v)$.
By Taylor's theorem 
$g(c)=g(c_0(\tau))-\phi'(\tau)h+O (h^2/L)$.
Hence, 
$$
b-g(c) = 
b - ( b_0(\tau) -\phi'(\tau) h) + O (v^2/L).
$$
By the definition of $b_0$ and the choice of $\tau$,
we also have
\[
    b-b_0(\tau)+\phi'(\tau)h
    =b+H'(\tau)+c\phi'(\tau)
    =F_{\bfp}'(\tau)\lesssim R^{-1}.
\]
So, $|b-g(c)|\lesssim R^{-1}+v^2/L$.
Hence, $Y_{v}(J_{L,\ell})
\lesssim K(g_{L,\ell},\frac{\kappa}{R}+\frac{v^2 \kappa}{L}) +v^2+1$
for a large $\kappa>1$.
\end{proof}

\begin{lemma}\label{le 2nd deriv} Let
be $I$ be an interval of length $\vert I\vert \asymp L\gtrsim 1 $.
Suppose $g: I\rightarrow \R$
is smooth and $g''(x)\asymp 1/L$ on $I$.
Then, 
$K(g,\Delta, I)\lesssim \Delta L + L^{2/3}$.
\end{lemma}
\begin{proof}
Let $\Delta>1/10$. Then, choose $c$ in 
at most $2L$
ways and then $b$ in at most $1+2\Delta$ ways.
Now suppose $\Delta\leq 1/10$. 
If $\Delta<L^{-1/3}$,
then we use the estimate $K(\Delta,L, I)\leq K(L^{-1/3},L)$.
It remains to consider $\Delta\in [L^{-1/3},1/10]$.
Now fix 
an even, non-negative Schwartz function $\eta: \R\rightarrow [0, \infty)$
so that $\eta \geq 1$ on $[-1,1]$, 
and $\supp\,(\widehat{\eta})\subseteq [-10,10]$.
Then,
$$K(g,\Delta) \leq \sum_{c\in I}\sum_{b\in \Z} 
\eta\Big( \frac{g(c)-b}{\Delta}\Big)
=
\Delta  
\sum_{c\in I}\sum_{u\in \Z}
\widehat{\eta}(u\Delta) e(ug(c))
$$
where we used Poisson summation 
for the last equation. The zero frequency $u=0$
contributes 
$\Delta \widehat{\eta}(0) L$ to the right hand side.
Fix $u>0$ (for $u<0$ use complex conjugation).
Using van der Corput's second derivative bound for exponential 
sums, see 
\cite[Corollary 8.13]{ik2004analytic}
(with $\lambda=  u/L$) yields
$
\sum_{c\in I}
e(ug(c))\lesssim L \sqrt{u/L}+ \sqrt{L/u}.
$
Thus, 
\begin{align*}
\Delta
\sum_{1\leq u\leq \frac{20}{\Delta}}
\sum_{c\in I}
e(ug(c))
 \lesssim
\Delta
\sum_{1\leq u\leq \frac{20}{\Delta}}
(\sqrt{uL}+ \sqrt{L/u}) 
 \lesssim
\sqrt{L/\Delta}+ \sqrt{L\Delta}.
\end{align*}
As $\Delta\in [L^{-1/3},1/10]$, 
we have $\sqrt{L\Delta}\leq \Delta L$
and $\sqrt{L/\Delta} \leq  L^{2/3} \leq 
\Delta L$.
\end{proof}
Now, we have everything in place for:
\begin{proof}[Proof of Proposition \ref{prop count v small}]
Suppose $1 \leq v\lesssim R^{1/3}$.
For $L\geq 1$, we apply
the second part of Lemma \ref{le bound W via K}
and Lemma \ref{le 2nd deriv} to infer
$Y_{v}(J_L) \lesssim v^2 + L^{2/3}$.
For $L\leq 1$, part (i) of Lemma 
yields 
$Y_{v}(J_{\leq 1})\lesssim v^2$.
Summing over the $O(\log R)$ 
many dyadic $L$ produces
$Y_{v}\lesssim v^2 + 
(\log R) (v^2 +R^{2/3}) \lesssim R^{2/3+\varepsilon}.$
Next, let $R^{-1} \lesssim v\lesssim 1$.
Due to Lemma \ref{le bound W via K}
(i) and Lemma \ref{le 2nd deriv}, the range $R^{-1}\lesssim L\lesssim 1$ contributes at most $O(R^\varepsilon)$ to $Y_{v}$. 
If $1\lesssim L \lesssim Rv^2$, then 
part (ii) of Lemma \ref{le bound W via K} implies 
$Y_{v}(J_L) \lesssim 1 + L^{2/3} 
\lesssim 1+R^{2/3}v^{4/3}$. 

Finally, when $Rv^2\lesssim L \lesssim R$, then 
we argue as follows.
Pick $t\in J_{L,\ell}$ so that 
$|F_{\bfp}(t)|, |F_{\bfp}'(t)\lesssim R^{-1}$
and $|F_{\bfp}''(t)|\asymp v$.
Suppose there exists $\tau\in J_{L, \ell}$ such that $c_0(\tau)=c$. Then
$ F_{\bfp}''(\tau)=0$ and by the mean value theorem,
$v\asymp|c-c_0(t)|\asymp L|\tau-t| $. Hence,
$|\tau-t|\asymp \frac{v}{L}$.
By Taylor's formula around $t$, 
$ |F_{\bfp}'(\tau)|\lesssim R^{-1}+\frac{v^2}{L}$
and also 
$$|F_{\bfp}(\tau)|\lesssim R^{-1}+\frac{v}{RL}+\frac{v^3}{L^2}.$$
If $L\ge K Rv^2$ for a sufficiently large fixed $K$, then
$v^2/L\le (KR)^{-1}$ and $v/L\le K^{-1}$.
The preceding bounds and the condition $F_{\bfp}''(\tau)=0$ therefore give
$\max\{|F_{\bfp}(\tau)|,\ |F_{\bfp}'(\tau)|,\ |F_{\bfp}''(\tau)|\}
    \le C_*R^{-1}$. We infer that $(a,b,c) $ is counted by $\cE(R)$. 
    
Otherwise, we conclude that $\vert c_0(\tau_0)-c\vert = \min_{t\in J_{L,\ell}} \vert c_0(t)-c\vert\lesssim v$ for one of the endpoints $\tau_0$ of $J_{\ell, L}$. Using Taylor's expansion again,
as in the previous case, we conclude that 
$\max\{|F_{\bfp}(\tau_0)|,\ |F_{\bfp}'(\tau_0)|\} \lesssim R^{-1}$ while $|F_{\bfp}''(\tau_0)|\lesssim v\lesssim 1$. Since $\tau_0$ is fixed, there are at most $O(1)$ many choices of $(a, b, c)$ which satisfy these conditions. Summing over the $O(\log R)$
many scales $L$ at each $v$, and then over $v$,
completes the proof.
\end{proof}

\section{Proof of Proposition \ref{prop lower bound}}
\label{subsec lower bound proof}
We abbreviate $\Gamma:=\Gamma_n$
throughout this subsection. Let $q\geq 1$. 
In \cite{chen2026sharp}, 
the authors and A. Seeger showed 
that
${N}_{\Gamma}(\delta,q)\gtrsim \sqrt{\delta q}$.
Hence, 
${N}_{\Gamma}(\delta,q)\leq\delta^{n-1} q$ 
fails when $ \delta \lesssim q^{-\frac{1}{2n-3}}$.
Hence, it only remains for us to examine the range 
$$
\delta\in D_q:=(c q^{-1/(2n-3)},1)
$$
for a fixed $c>0$. We shall show, by using
the subsequent lemma, that  
$\delta \in D_q$ implies
\begin{equation}\label{eq lower bound count}
N_{\Gamma}(\delta, q)\gtrsim 
\delta^{m-1+\frac{1}{m+1}}q^{1-\frac{1}{m+1}}
\quad \mathrm{for\,any\,}\,
2\leq m\leq n-1.
\end{equation}
Assuming \eqref{eq lower bound count}
to be correct for the moment, the assumption of Proposition \ref{prop lower bound} implies for $\delta\in D_q$ that
$$
\delta^{n-1}q\geq N_{\Gamma}(\delta, q)\gtrsim
\max_{2\leq m \leq n-1}
\delta^{m-1+\frac{1}{m+1}}q^{1-\frac{1}{m+1}}.
$$
After dividing by $\delta^{n-1}q$ and replacing $m$ by $n-d$, this is exactly the second condition in \eqref{eq opt eq}.
The same computation as in \eqref{eq optimization}
shows that the above implies $\delta \gtrsim q^{\alpha(n)}$.

We now prove \eqref{eq lower bound count}. We shall need the following lemma.
\begin{lemma}\label{le covering radius}
Let $d\geq 1$ and consider the box $B_s=[-s,s]^d$.
Suppose a set $\cS\subseteq \R^{d}$
has covering radius $T>0$, that is 
$\R^d= \cS +  B_T$.
Then, $\# \cS \cap B_r \gtrsim_d (r/T)^d$ 
provided $r>4T$.
\end{lemma}
\begin{proof}
Notice that for each $\mathbf y\in B_{r/2-T}$ 
there exists $\mathbf z\in\cS$ with
$\|\mathbf y-\mathbf z\|_\infty\leq T$.
By the triangle inequality, 
$\mathbf z\in B_{r/2}$.
So,
$
B_{r/2-T}\subseteq
\bigcup_{\mathbf z\in\cS\cap B_{r/2}}
(\mathbf z+B_T)
$ 
and
$
(r-2T)^d
\leq \#(\cS\cap B_{r/2})(2T)^d.
$
\end{proof}
\begin{proof}[Proof of \eqref{eq lower bound count}]
Let $T=(\delta/q)^{1/(m+1)}$. Notice that
$\delta/T=qT^m=(q\delta^m)^{1/(m+1)}$
tends to infinity for $\delta\in D_q$ as $q\to\infty$,
since $m<2n-3$.
Let $\varepsilon>0$ be small.
We start by 
restricting $a_1$ to $I=qT\cdot(3/4-\varepsilon,3/4+\varepsilon)$.
For $t=a_1/q$ and $i>m$ we have $qt^i\leq qT^{m+1}=\delta$, so we may
take $a_{m+1}=\cdots=a_n=0$ when trying 
to find many $(a_2,\ldots,a_n)\in\Z^{n-1}$
satisfying $\vert q (a_1/q)^i-a_i\vert \leq \delta$
for $i=1,\ldots,n$.
To deal with the first $m$ coordinates, consider
\[
 B_r=[-r,r]^{m-1},\qquad
 \mathbf v(x)=(v_i(x))_{i=2}^m=\big(q(x/q)^i\big)_{i=2}^m.
\]
Counting $(a_2,\ldots,a_m)$ in the shifted box $\mathbf v(a_1)+B_\delta$ gives
\[
 N_\Gamma(\delta,q)\geq\sum_{a_1\in I\cap\Z}
 \#\bigl(\Z^{m-1}\cap(\mathbf v(a_1)+B_\delta)\bigr).
\]
Dealing with the count
for an individual choice of $a_1$
is delicate since the box $B_\delta$ has a small 
volume so the averaging over $a_1$ is the key.
Let $J\subset I$ be an interval of length $CT^{1-m}$, 
with $C=C(n)$
sufficiently large. 
We claim that 
$\mathcal S_J:=\bigcup_{a_1\in J\cap\Z}
(\Z^{m-1}-\mathbf v(a_1))$
has covering radius $r=O(T)$.
Assuming this claim to be correct for the moment.
We decompose $I$ into 
pairwise disjoint open intervals $J_k$ of length $CT^{1-m}$.
In view of $qT^m=\delta/T\to\infty$
there are 
$ |I|/T^{1-m} \asymp qT^m$ many such subintervals.
By Lemma \ref{le covering radius}, we know 
$\#\mathcal S_{J_k}\cap B_\delta \gtrsim (\delta/T)^{m-1}$.
Summing over the $\asymp qT^m$ many different $J_k$ yields
\[
 N_\Gamma(\delta,q)\gtrsim
qT^m\left(\frac{\delta}{T}\right)^{m-1}
 =\delta^{m-1}qT
 =\delta^{m-1+\frac{1}{m+1}}q^{1-\frac{1}{m+1}}.
\]

Fix $k$ and write $J=J_k$. 
It remains to verify that each $S_{J_k}$ has
covering radius $O(T)$.
Choose $\mathbf y=(y_2,\ldots,y_m)\in\mathbb R^{m-1}$. 
Let $x$ be the center of $J$. 
For $j=m,\ldots,2$, perturb $x$ until 
$y_j+v_j(x)$ reaches its nearest integer. 
Since $v_j'(x)\asymp T^{j-1}$ on $I$, 
this varies $x$ by $O(T^{1-j})$.
It changes each previously treated coordinate $i>j$ by
$O(T^{i-j})=O(T)$. Finally round $x$ to the nearest integer $a_1$, changing
each coordinate by $O(T)$. The total distance moved is $O(T^{1-m})$, so
$a_1\in J$ by the choice of $C$, and
$\operatorname{dist}_\infty(\mathbf y+\mathbf v(a_1),\Z^{m-1})\lesssim T$,
as claimed.
\end{proof}

\appendix

\section{The Frenet frame} 
\label{app sec frenet frame}
Let $\bfe_1, \dots, \bfe_{d_0}$ denote the Frenet frame associated to a non-degenerate curve $\cM:=\{\bfg(t): t\in [-2, 2],\}$
with $\bfg: [-2, 2]\to \mathbb{R}^{d_0}$; that is, 
the orthonormal system obtained from applying the Gram--Schmidt process to $\bfg^{(1)}(t), \dots, \bfg^{(d_0)}(t)$.
We recall the \textit{Frenet--Serret} equations
\begin{align*}
\bfe_1'(t) &= \tilde{\kappa}_1(t) \bfe_2(t),\\
\bfe_r'(t) &= -\tilde{\kappa}_{r-1}(t) \bfe_{r-1}(t) + \tilde{\kappa}_r(t) \bfe_{r+1}(t) \qquad \textrm{for $2 \leq r \leq d_0-1$,} \\ 
\bfe_{d_0}'(t) &= -\tilde{\kappa}_{d_0-1}(t) \bfe_{d_0-1}(t)
\end{align*}
where $\tilde{\kappa}_1, \dots, \tilde{\kappa}_{d_0-1}$ are formed by taking the product of the curvature functions associated to $\bfg$ with the speed factor $|\bfg'(t)|$. 

Let $U$ be an open set containing $[-2, 2]$ over which $g$ is non-degenerate. For each $t \in U$, there exists some $1 \leq k \leq d_0$ such that $\bfe_{d_0,k}(t) \neq 0$, where $\bfe_{n,k}(t)$ denotes the $k$th component of $\bfe_{d_0}(t)$. 
Using 
the continuity of the Frenet frame and compactness arguments, 
by passing to a local portion of the curve, scaling, translating and relabelling the coordinates, we may assume without loss of generality that $\bfe_{d_0, d_0}(t) \neq 0$ for all $t \in U$. 
We define functions $\tilde{\bfF} \colon [-2,2] \to \mathbb{R}^{d_0}$, $\tilde{\bff} \colon [-2,2] \to \mathbb{R}^{d_0-1}$ and $\bfF \colon [-2,2] \to \mathbb{R}^{d_0+1}$ by
\begin{equation}
    \tilde{\bfF}(t) :=
    \frac{1}{\bfe_{d_0, d_0}(t)} \bfe_{d_0}(t), \qquad \tilde{\bfF}(t)=
     \begin{bmatrix} 
     \tilde{\bff}(t) \\ 1 
     \end{bmatrix} 
     \qquad \bfF(t):=\begin{bmatrix} 
     -\bfg(t)\cdot \tilde{\bfF}(t)\\\tilde{\bff}(t)  
     \end{bmatrix}.
\end{equation}

The following lemma is a slightly stronger version of Lemma 4.1 in \cite{hicksri25} (also see \cite{bghs}).

\begin{lemma}\label{lem: nondeg} The map $\tilde{\bff} \colon [-2,2] \to \R^{d_0-1}$ parametrizes a nondegenerate curve, i.e.
\begin{equation}
\label{eq det minor}
    \det
    \begin{pmatrix}
        \tilde{\bff}^{(1)}(t) & \cdots & \tilde{\bff}^{(d_0-1)}(t)
    \end{pmatrix}
    \neq 0
    \qquad 
    \textrm{for all $t \in [-2,2]$.}
\end{equation}  
\end{lemma}
Moreover, we also have
\begin{equation}
\label{eq full nondeg}
    \det
    \begin{pmatrix}
        \bfF(t)& \bfF^{(1)}(t) & \cdots & \bfF^{(d_0)}(t)
    \end{pmatrix}
    \neq 0
    \qquad 
    \textrm{for all $t \in [-2,2]$.}
\end{equation}
\begin{proof}
 Let $k\in \{1, \ldots, d_0\}$. It follows from the Frenet--Serret equations above that
\begin{equation}
\label{eq: nondeg 1}
    \tilde{\bfF}^{(r)}(t) \in \mathrm{span}\big\{ \bfe_{d_0-r}(t), \dots, \bfe_{d_0}(t) \big\} \qquad \textrm{for $1 \leq r \leq d_0-1$.}
\end{equation} 
Indeed, it is not difficult to show that
\begin{equation}\label{eq: nondeg 2}
\Tilde{\bfF}^{(r)}(t) \cdot \bfe_{d_0-r}(t) = (-1)^r \prod_{j = d_0-r}^{d_0-1} \tilde{\kappa}_{j}(t) \bfe_{d_0, d_0}(t)^{-1} \neq 0.
\end{equation}
Thus, if we express the vectors $\tilde{\bfF}^{(r)}(t)$ in terms of the orthonormal basis formed by the $\bfe_r(t)$, then \eqref{eq: nondeg 1} implies that the $d_0 \times (d_0-1)$ matrix formed by these vectors is triangular with the nonzero elements \eqref{eq: nondeg 2} along the anti-diagonal. Thus, it has full rank. Since 
 \begin{equation*}
     \Tilde{\bfF}^{(r)}(t) = \begin{bmatrix} 
     \tilde{\bff}^{(r)}(t) \\ 0 
     \end{bmatrix}
     \qquad \textrm{for $1 \leq r \leq d_0-1$,}
 \end{equation*}
we obtain \eqref{eq det minor}. 
Next, to establish \eqref{eq full nondeg}, set
$$
    \bGam(t):=
    \begin{bmatrix}
        1\\ \bfg(t)
    \end{bmatrix},
    \qquad
    \omega(t):=\tilde{\bfF}(t)\cdot \bfg^{(d_0)}(t).
$$
By the definition of the Frenet frame and the nondegeneracy of $\bfg$, it follows that
$$
    \omega(t)
    =
    \frac{\bfe_{d_0}(t)\cdot \bfg^{(d_0)}(t)}
         {\bfe_{d_0,d_0}(t)}
    \neq 0.
$$
Further, using the definition of $\bfF$ and the fact that $\bfe_{d_0}$ is orthogonal to $\bfg^{(1)},\dots,\bfg^{(d_0-1)}$, we get
$\bfF(t)\cdot\bGam^{(s)}(t)=0$ for $0\leq s\leq d_0-1$ and $\bfF(t)\cdot\bGam^{(d_0)}(t)=\omega(t).$
It follows from repeated differentiation of these equations that
\begin{equation}\label{eq: dual-antidiagonal}
    \bfF^{(r)}(t)\cdot\bGam^{(s)}(t)
    =
    \begin{cases}
        0, & r+s<d_0,\\
        (-1)^r\omega(t), & r+s=d_0.
    \end{cases}
\end{equation}
We conclude that the $(d_0+1)\times(d_0+1)$ matrix given by
$$
    M(t):=
    \bigl(\bfF^{(r)}(t)\cdot\bGam^{(s)}(t)\bigr)_{r,s=0}^{d_0}=\begin{pmatrix}
        \bfF(t)&\bfF^{(1)}(t)&\cdots&\bfF^{(d_0)}(t)
    \end{pmatrix}^{\mathsf T}
    \begin{pmatrix}
        \bGam(t)&\bGam^{(1)}(t)&\cdots&\bGam^{(d_0)}(t)
    \end{pmatrix},
$$
is lower anti-triangular, with non-zero entries on the anti-diagonal.
So $M(t)$ is invertible.
So, \eqref{eq full nondeg} follows from
$
    \det
    \begin{pmatrix}
        \bGam(t)&\bGam^{(1)}(t)&\cdots&\bGam^{(d_0)}(t)
    \end{pmatrix}
    =
    \det
    \begin{pmatrix}
        \bfg^{(1)}(t)&\cdots&\bfg^{(d_0)}(t)
    \end{pmatrix}
    \neq 0.
$
    
\end{proof}

\begin{lemma}
\label{le number of crits uniformly bounded}
Let $\bfv=(v_1,\ldots,v_m):\mathbb{R}\to \mathbb{R}^m$ be a smooth function supported in a compact
interval $I$ satisfying
$W(v_1,\ldots,v_m):=\det(v_i^{(j-1)})_{1\leq i,j\leq m}\neq0$
on $I$. For $\bxi\in \R^m\setminus\{\bzero\}$, we define the map $V_{\bxi}: t\mapsto \bxi\cdot \bfv(t) $. Then:

(i) The map $V_{\bxi}$ has
$O_{\bfv}(1)$ many zeroes in $I$. In particular, if $\bfw: \mathbb{R}\to \mathbb{R}^m$ is nondegenerate in a neighborhood of $I$, then every
nonzero $\bxi\cdot\bfw$ has $O(1)$ critical points, by taking
$v_i=w_i'$.

(ii) For each $L>0$, the set $\{t\in I: |V_{\bxi}(t)|\asymp L\}$ can be covered by $O(1)$ many intervals, such that $V_{\bxi}$ has constant sign on each. The set $\{t\in I: |V_{\bxi}(t)|\lesssim L\}$ can also be covered by $O(1)$ many intervals.
\end{lemma}
\begin{proof}
By rescaling $\bxi$, if need be, 
we can assume $\Vert \bxi\Vert_2 =1$. By the assumption on the Wronskian $W(v_1, \ldots, v_m)$, we have 
$\max_{0\leq r<m}|V_{\mathbf \bxi}^{(r)}(t)|\gtrsim 1$. Thus we can decompose $I$ into $O(1)$ many sub-intervals $\{I_{\nu}\}$, uniformly in $\mathbf \xi$, such that for each $I_{\nu}$, there exists some $0\leq r\leq m-1$ such that $\inf_{t\in I_{\nu}}|V_{\bxi}^{(r)}(t)|\gtrsim 1$. Repeated application of Rolle's theorem proves (i). 

Using the non-degeneracy assumption, we also deduce that $I$ can be decomposed into finitely many sub-intervals $I_\nu$ such that 
$\psi_\nu=v_{i_\nu}$ with $|\psi_\nu|\asymp 1$
on $I_\nu$. On each such sub-interval, the equations 
$$V_{\mathbf \xi}(t)/\psi_\nu(t)=s\implies V_{\mathbf \xi-s\mathbf e_{i_\nu}}(t)=0$$ has $O(1)$ solutions
unless the quotient is constant. We conclude
that the sets
$$
\{t\in I_\nu:|V_{\mathbf \xi}(t)/\psi_\nu(t)|<L\},
\qquad
\{t\in I_\nu:L\leq|V_{\mathbf \xi}(t)/\psi_\nu(t)|<2L\}
$$
are the union of $O(1)$ many-intervals. Further, on each sub-interval of the second set, $V_{\mathbf \xi}$ has constant
sign and $|V_{\mathbf \xi}|\asymp L$, while on each sub interval of the first set, $|V_{\mathbf \xi}|\lesssim L$.
All constants are independent of $\mathbf a,L$ and depend only
on $I$ and $\bfv$, but are independent of $\bxi$.
\end{proof}

\section{Integration by Parts}
\label{sec app ibp}
Let $h\in C_c^\infty (\R)$ and $\psi\in C^\infty(\R)$ be real-valued functions such that 
$\psi'\neq 0$ on the support of $h$. Consider the differential operator $\cL$
given by $ \cL h
= - \: \frac{\mathrm d}{\mathrm dx} \left(\frac{h}{\psi'}\right).$ Thus, we can express an $N$-fold integration by parts as
$
\int_{\R} e(\psi(x)) 
h(x) dx = 
(2\pi \mathrm{i})^{-N} 
\int_{\R} e(\psi(x)) \,
\cL^{N}\! h(x) \rd x
$
for $N\geq 1$. 
One  can express $\cL^{N}h $ efficiently using the following calculus lemma which can be found e.g.   in the appendix of \cite{ACPS}.

\begin{lemma}
\label{lem partial}
Let $N$ be a positive integer.
Then 
there exists an integer $V=V(N)\geq 1$ and complex coefficients $c_{N, 1}, \ldots, c_{N, V}$ so that
$$
\cL^{N} h = \sum_{\nu=1}^{V} c_{N,\nu} h_{N,\nu},
\quad 
\text{ where } 
\quad
h_{N,\nu} = \frac{h^{(\kappa_0)}}{(\psi')^{N}} \prod_{l=1}^L \frac{\psi^{(\kappa_l+1)}}{\psi'},
$$
for some non-negative integer $\kappa_0$ 
and integers 
$\kappa_1, \ldots, \kappa_L\geq 1$ satisfying $\kappa_0+\sum_{l=1}^L\kappa_l=N.$
\end{lemma}

\bibliography{ref}
\end{document}